\documentclass[10pt]{amsart}

\usepackage{amsmath,amsrefs, amssymb,xcolor,hyperref}
\usepackage{graphicx}
\usepackage{dsfont}

\numberwithin{equation}{section}

\newcommand{\R}{\mathbb{R}}

\def\al{{\alpha}}        
\def\La{{\Lambda}}

\def\la{{\lambda}}

\def\ep{{\varepsilon}}

\def\phi{{\varphi}}

\DeclareMathAlphabet{\doba}{U}{msb}{m}{n}

\gdef\mR{\doba{R}}         
\gdef\mS{\doba{S}}

\def\Vol{{\mathop{\rm Vol}}}    
 
\def\ker{{\mathop{\rm Ker}}}
      
\def\Scal{{\mathop{\rm Scal}}}

\newcommand{\ve}{\varepsilon}
\newcommand{\vp}{\varphi}
\newcommand{\bal}{\begin{aligned}}
\newcommand{\eal}{\end{aligned}}
\newcommand{\ben}{\begin{equation}}
\newcommand{\een}{\end{equation}}
\newcommand{\ee}{\end{equation*}}

\newcommand{\NN}{\mathcal{N}}

\def \ep{\epsilon}

\theoremstyle{plain}

\newtheorem{theo}{Theorem}[section]
\newtheorem{prop}[theo]{Proposition}
\newtheorem{lemme}[theo]{Lemma}
\newtheorem{corol}[theo]{Corollary}
\newtheorem{conj}{Conjecture}
\newtheorem{rem}{Remark}[section]

\begin{document}

\title[A Weyl Law for conformal eigenvalues and CLR inequalities]{A Weyl law for conformal eigenvalues and Cwikel--Lieb--Rozenblum inequalities on manifolds}

\author{Emmanuel Humbert}

\address{Emmanuel Humbert, Universit\'e de  Tours, CNRS, Universit\'e d'Orl\'eans, IDP UMR 7013, 37200 Tours, France}
\email{humbert@univ-tours.fr}

\author{Romain Petrides}

\address{Romain Petrides, IMJ-PRG, Universit\'e Paris Cit\'e, B\^atiment Sophie Germain 75205 Paris Cedex 13, France}
\email{romain.petrides@imj-prg.fr }

\author{Bruno Premoselli}

\address{Bruno Premoselli, Universit\'e Libre de Bruxelles, Service d'analyse, CP 214, Boulevard du Triomphe, B-1050 Bruxelles, Belgique}
\email{bruno.premoselli@ulb.be}

\thanks{E.H. is supported by the project Einstein-PPF (\href{https://anr.fr/Project-ANR-23-CE40-0010}{ANR-23-CE40-0010}) and  La Gabare
(\href{https://anr.fr/Projet-ANR-25-CE40-7296}{ANR-25-CE40-7296}), funded by the French National Research Agency. 
B.P. is supported by the FNRS via the funding MIS F.4550.26.}

\begin{abstract} 
Let $(M,g)$ be a closed Riemannian manifold of dimension $n\geq 3$. Let $k_+\geq 1$ be such that the $k_+$-th eigenvalue of the conformal Laplacian is positive. For $k \ge k_+$ we denote by $\Lambda_k(M,[g])$ the infimum value of $k$-th eigenvalue of the conformal Laplacian among metrics of volume $1$ in the conformal class of $g$, which is called the $k$-th conformal eigenvalue of $(M,g)$. We investigate a Weyl law for the invariants $(\Lambda_k(M,[g]))_{k \ge k_+}$. We first prove that $\Lambda_{\infty}(M,[g]) = \liminf_{k \to + \infty} \Lambda_k(M,[g]) k^{-2/n}$ exists and is bounded from above and below by explicit constants that only depend only on the dimension of $M$. We then investigate the value of $\Lambda_\infty(M,[g])$ and establish a deep connection between the optimality of $\Lambda_{\infty}(M,[g])$ and the (non-)existence of extremal metrics for infinitely many conformal eigenvalues. In the course of our proofs we relate the optimal constants in Weyl's law to Cwikel--Lieb--Rozenblum constants on $(M,g)$. 
\end{abstract}

\maketitle

\section{Introduction and statement of the results}

\subsection{Statement of the results}

Let $(M,g)$ be a closed Riemannian manifold of dimension $n \ge 3$. Throughout this paper \emph{closed} will mean compact, connected and without boundary. In the following we will denote by 
$$P_g:= \Delta_g + \frac{n-2}{4(n-1)} \Scal_g$$ the conformal Laplacian in $M$, where $\Delta_g = - \text{div}(\nabla \cdot)$ and where $\Scal_g$ denotes the scalar curvature of $(M,g)$. We recall that it satisfies the following conformal covariance property: if $\beta \in C^{\infty}(M), \beta >0$ in $M$, and if we let $h = \beta g$,  then 
\begin{equation} \label{conf:inv}
 \beta^{\frac{n+2}{4}} P_h(\beta^{-\frac{n-2}{4}} u) = P_g (u) \quad \text{ for every } u \in C^\infty(M).
 \end{equation}
 Since $M$ is compact, $P_g$ has discrete spectrum and its eigenvalues are denoted by 
$$\la_1(g) < \la_2(g) \leq ... \leq \la_k(g) \rightarrow_{k \to +\infty} +\infty.$$  
A well-known consequence of \eqref{conf:inv} is that the numbers 
\begin{equation} \label{def:kplus}
k_- = \max \big\{k \geq 1,  \la_k(g)<0 \big\} \quad \text{ and } \quad  k_+= \min  \big \{k \geq 1, \la_k(g)>0 \big\}
\end{equation}
are conformal invariants of $(M,[g])$ (see  El Sayed \cite{ElSayed}). A simple observation is that $P_g$ is coercive in $H^1(M)$ if and only if $k_+=1$.

In this paper we are interested in minimising the \emph{positive} eigenvalues of $P_h$ as $h$ runs through the conformal class $[g]$ of $g$. We define the so-called {\em conformal eigenvalues} of $P_g$ as follows: if $k \ge k_+$,
\begin{equation} \label{defLambdak}
\La_k(M,[g]) = \inf_{h \in [g]} \la_k(h) \Vol(M,h)^{\frac{2}{n}}.
\end{equation}
 In the case where $(M,g)$ is conformally diffeomorphic to the round sphere $(\mS^n, g_0)$ we will simply denote $\La_k(\mS^n,[g_0])$ by $\La_k(\mS^n)$.  We call the sequence $\left(\Lambda_k(M,[g])\right)_{k \geq k_+}$ the  \emph{conformal spectrum of $(M,[g])$}. These conformal invariants have been introduced by  Ammann--Humbert in \cite{AmmannHumbert} as a generalisation of the celebrated Yamabe invariant. In the special case where $k=k_+=1$, that is when $P_g$ is coercive, indeed, $\Lambda_1(M,[g])$ coincides with the Yamabe invariant of the conformal class $(M,[g])$ (see for instance \eqref{yamabe:coercif} below) and is well-understood. When $k \ge 2$ or $P_g$ is not coercive, however, the invariant $\Lambda_k(M,[g])$ defines a much more involved variational problem: understanding whether it is attained requires subtler considerations, in particular since its extremal metrics may be singular. We have investigated these issues in detail in Humbert--Petrides--Premoselli \cite{HumbertPetridesPremoselli}, where we have established a  variational theory for renormalised eigenvalue functionals of the type $h \mapsto \la_k(h) \Vol(M,h)^{\frac{2}{n}}$ when $h$ belongs to the $L^{\frac{n}{2}}(M)$-closure of $[g]$. Our results in  \cite{HumbertPetridesPremoselli} also cover the case of negative\footnote{which are, in turn, \emph{maximised} over $[g]$, and are always attained at an extremal, albeit singular, metric.} eigenvalues of $P_g$ but in this paper we will only focus on positive eigenvalues.

\medskip

We proved in \cite[Theorem 1.10]{HumbertPetridesPremoselli} that $\La_k(M,[g]) >0$ for every $k \ge k_+$ and that the sequence $\left(\Lambda_k(M,[g])\right)_{k \geq k_+}$ is increasing, but we could not determine whether it diverges or stays bounded as $k \to + \infty$. The goal of this paper is to provide an answer to this question: we study the asymptotic behaviour of $\La_k(M,[g])$ as $k\to+\infty$ and discuss its optimality. The asymptotic behavior of $\Lambda_k(M,[g])$ as $k \to + \infty$ has profound implications on the existence of extremal metrics for conformal eigenvalues, which we also discuss below.

\medskip

We first prove a general lower bound on $\Lambda_k(M,[g])$:
\begin{theo} \label{theo.main'} 
Let $(M,g)$ be a closed manifold of dimension $n \ge 3$. There is a constant $C(M,[g])\geq 0$ depending only on the conformal class of $g$ such that for all $k \geq k_+$,
\begin{equation}\label{eq:ineqmain}\Lambda_k(M,[g]) \geq \Lambda_1(\mathbb{S}^n) \left( e^{-1}  k^{\frac{2}{n}} - C(M,[g]) \right).\end{equation}
\end{theo}
In the coercive case, we have a slightly different statement:
\begin{theo} \label{thmLiYau} 
Let $(M,g)$ be a closed manifold of dimension $n \ge 3$. Assume that $P_g$ is coercive. Then, for every $k \ge 1$,
\begin{equation}\label{eq:ineqmaincoercive}
\La_k(M,[g]) \geq e^{-1} \La_1(M,[g]) k^{\frac{2}{n}}.\end{equation}
\end{theo}
The right-hand sides of \eqref{eq:ineqmain} and \eqref{eq:ineqmaincoercive} grow as $k^{\frac{2}{n}}$ as $k \to + \infty$, which is precisely the order of growth encountered in standard versions of the Weyl law for fixed elliptic operators. The conclusions of Theorems \ref{theo.main'} and \ref{thmLiYau} cover different regimes. Theorem \ref{thmLiYau}, on the one hand, provides a global positive lower bound, which is valid for every $k \ge 1$ (recall that if $P_g$ is coercive we have $k_+=1$). Theorem \ref{theo.main'}, on the other hand, covers the general non-coercive case and provides a better constant in front of $k^{\frac{2}{n}}$: Aubin's rigidity criterion for the Yamabe invariant (see Aubin \cite{AubinYamabe} and Schoen \cite{SchoenYamabe}) indeed implies, in the notation of conformal eigenvalues,  that $\La_1(M,[g]) < \La_1(\mS^n)$ unless $(M,g)$ is conformally diffeomorphic to the round sphere $(\mS^n, g_0)$. In particular the explicit constant $e^{-1}\Lambda_1(\mathbb{S}^n)$ in \eqref{eq:ineqmain} depends only on the dimension $n$ but not on the conformal class. The constant $C(M,[g])$, in turn, does depend on, $[g]$ but is explicit: it is the infimum, over Yamabe metrics in the conformal class $[g]$, of a second best-constant in a family of Sobolev inequalities (see \eqref{eq:BconfABprog} below). Theorem \ref{theo.main'} thus provides a better lower bound on $\Lambda_k(M,[g])$ as $k \to + \infty$, which however may only be positive for large values of $k$. It should however be remarked that the constants in front of $k^{\frac{2}{n}}$ in \eqref{eq:ineqmain} and \eqref{eq:ineqmaincoercive} are both likely to be non-optimal, as we discuss in detail in Section \ref{sec:optCLReigen}. The improvement from Theorem \ref{thmLiYau} to Theorem \ref{theo.main'} is comparable to refinements of upper bound results for the conformal eigenvalues of the Laplacian: see for instance Hassanezhad \cite{Hassannezhad} which improves the results from Korevaar \cite{Korevaar}.

\medskip

Theorems  \ref{theo.main'} and \ref{thmLiYau} so far only provide lower bounds on $\Lambda_k(M,[g])$. In order to obtain an equivalent we first recall a few results from \cite{HumbertPetridesPremoselli}. We proved in \cite[Proposition 6.3]{HumbertPetridesPremoselli} by test-function arguments that  
\begin{equation} \label{subadditive}
\Lambda_{k+\ell}(M,[g])^{\frac{n}{2}} \leq \Lambda_{k}(M,[g])^{\frac{n}{2}} + \Lambda_{\ell}(\mS^n)^{\frac{n}{2}} \quad \text{ for every } k \geq k_+, \ell \geq 1
\end{equation}
and that 
    \begin{equation} \label{upperlim}
\Lambda_k(M,[g]) \leq \Lambda_{k-k_++1}(\mS^n) \quad \text{ for every } k \ge k_+. 
\end{equation} 
Equation \eqref{subadditive} applied in the case where $(M,g)$ is the round sphere $(\mS^n, g_0)$ implies that the sequence $(\Lambda_k(\mS^n))_{k \ge 1}$ is subadditive. Then, Fekete's subadditive Lemma \cite{Fekete} ensures that 
\begin{equation} \label{fekete}
\begin{aligned}
 \Lambda_\infty(\mS^n) : = \lim_{k \to + \infty} k^{- \frac{2}{n}}  \Lambda_{k}(\mS^n)  = \inf_{k \ge 1}k^{- \frac{2}{n}} \Lambda_{k}(\mS^n)
 \end{aligned} 
 \end{equation}
 exists and is finite. If $(M,g)$ is any closed manifold, we now define 
$$   \Lambda_\infty(M,[g]) =  \liminf_{k \to \infty}  k^{-\frac{2}{n}} \Lambda_k(M,[g])  $$
which we call the \emph{density at infinity} of the conformal spectrum $\left(\Lambda_k(M,[g])\right)_{k \geq k_+}$. It follows from  \eqref{upperlim} that this $\liminf$ is finite, and that 
  \begin{equation}  \label{laMlaS}
  \Lambda_\infty(M,[g]) =  \liminf_{k \to \infty}  k^{-\frac{2}{n}} \Lambda_k(M,[g]) \leq  \limsup_{k \to \infty}  k^{-\frac{2}{n}} \Lambda_k(M,[g]) \leq  \Lambda_\infty(\mS^n).
  \end{equation}
Combining \eqref{laMlaS} with Theorem \ref{theo.main'} we readily obtain the following result:

\begin{theo} \label{theo:main}
Let $(M,g)$ be a closed manifold of dimension $n \ge 3$. There exists a positive real number $\Lambda_\infty(M,[g])$, which is a conformal invariant of $(M,[g])$, such that 
\begin{equation} \label{Lambdaleq}
 \liminf_{k \to \infty}  k^{-\frac{2}{n}} \Lambda_k(M,[g])  =\Lambda_{\infty}(M,[g]). 
\end{equation}
We furthermore have $\Lambda_\infty(M,[g]) \ge e^{-1} \Lambda_1(\mathbb{S}^n) $. 
 \end{theo}

\medskip

We finally investigate the conformal invariant $\Lambda_\infty(M,[g])$ in \eqref{Lambdaleq} and its connection with the existence of extremal metrics for conformal eigenvalues. Extremal metrics for $\Lambda_k(M,[g])$ are possibly singular metrics in the $L^{\frac{n}{2}}(M)$--closure of $[g]$ which realise the infimum in the definition of $\Lambda_k(M,[g])$:
we refer to Section \ref{sec:optCLReigen} below for their precise definition based on our analysis in \cite{HumbertPetridesPremoselli}. In our last result we investigate whether Theorem \ref{theo:main} can be improved into a true Weyl law for the conformal spectrum $(\Lambda_k(M,[g]))_{k \ge k_+}$ with optimal (in the sense of largest) constant $\Lambda_\infty(\mS^n)$. We highlight a profound and entirely new connection with the existence of \emph{infinitely many} extremal metrics for the conformal spectrum of $(M,g)$: 
\begin{theo} \label{theo:super}
Let $(M,g)$ be a closed manifold of dimension $n \ge 3$. Assume that 
\begin{equation} \label{gap:infini}
  \Lambda_\infty(M,[g]) < \Lambda_\infty(\mS^n).
  \end{equation}
 Then there are infinitely many integers $k \geq k_+$ such that $\Lambda_k(M,[g])$ admits an extremal metric.
\end{theo}
Theorem \ref{theo:super} thus establishes that the following striking dichotomy holds true:
\begin{enumerate}
    \item Either $\Lambda_\infty(M,[g]) = \Lambda_\infty(\mS^n)$, in which case all the inequalities in \eqref{laMlaS} are actually equalities, and therefore the conformal spectrum $(\Lambda_k(M,[g]))_{k \ge k_+}$ satisfies a genuine Weyl law (which we will call a \emph{conformal} Weyl law):
\begin{equation} \label{Lambdaleq:2}
 \lim_{k \to \infty}  k^{-\frac{2}{n}} \Lambda_k(M,[g])  =\Lambda_{\infty}(\mS^n). 
\end{equation}
  
    \item Or $\Lambda_\infty (M,[g]) < \Lambda_\infty(\mS^n)$ and there exist infinitely many integers $k \geq k_+$ such that the conformal eigenvalue $\Lambda_k(M,[g])$ admits an extremal metric.
\end{enumerate}

Both situations have remarkable implications. If the first alternative holds true, the conformal Weyl law \eqref{Lambdaleq:2} shows that a phenomenon of homogeneisation takes place at infinity, where the conformal eigenvalues $\Lambda_k(M,[g])$ eventually behave as the conformal eigenvalues of the round sphere; the conformal geometry of $(M,g)$ is therefore likely hidden in the higher-order terms in their expansion. If the second alternative holds true, infinitely many conformal eigenvalues are attained, a result which has never been observed before. So far we have not been able to produce explicit examples for which the strict gap \eqref{gap:infini} holds true, but Theorem \ref{theo:super} provides strong motivation to investigate this. An obstacle to proving \eqref{gap:infini} is that the numerical value of $\Lambda_\infty(\mS^n)$ is currently unknown, although $\Lambda_\infty(\mS^n)$ is known to be equal to the inverse of the optimal constant in the Cwikel--Lieb--Rozenblum inequality in $\R^n$. We comment on this in detail in Section \ref{sec:optCLReigen} below.

\medskip

Condition \eqref{gap:infini} is directly inspired from Aubin's \cite{AubinYamabe} celebrated gap existence criterion for the Yamabe problem, which reads as $\Lambda_1(M,[g]) < \Lambda_1(\mS^n)$. Existence gap theorems in conformal geometry have been the subject of intensive research in the last decades. For conformal optimisation problems for eigenvalues of the Laplacian we mention Petrides \cites{Petrides2,Petrides3,Petrides4, Petrides6}, Nadirashvili--Sire \cite{NadirashviliSire1}, Karpukhin--Stern \cite{KSminmax}. For the conformal Laplacian and problem \eqref{defLambdak}, we have proven an optimal gap theorem in  \cite[Theorem 1.2]{HumbertPetridesPremoselli}. All the gap theorems cited above provide criteria to determine whether a conformal eigenvalue \emph{of fixed index} is attained. By contrast, the originality of Theorem \ref{theo:super} is that one single strict inequality \eqref{gap:infini} on the density at infinity, if satisfied, would ensure at once that \emph{infinitely many conformal eigenvalues} $\Lambda_k(M,[g])$, for $k \ge k_+$, admit extremal metrics.  Conversely, the contrapositive of Theorem \ref{theo:super} would tell us that $\Lambda_\infty(M,[g]) = \Lambda_\infty(\mS^n)$ if we can show that only finitely many conformal eigenvalues admit extremals. Contrapositives of gap theorems have been successfully used to obtain optimal bounds in several contexts. In the context of Laplace eigenvalues on surfaces, optimal upper bounds where computed in Karpukhin--Nadirashvili--Penskoi--Pokterovich \cite{KNPP} on the sphere, and in Karpukhin \cite{KarpukhinInvent} on the projective plane. These results used the gap theorem in Petrides \cite{Petrides3} (see also Karpukhin--Nadirashvili--Penskoi--Pokterovich \cite{KNPP2}). In the context of GJMS operators, we deduced from our gap theorem \cite[Theorem 1.2]{HumbertPetridesPremoselli} the optimal lower bound for the second eigenvalue in the conformal class of the round sphere (this was later generalised to metrics in a neighbourhood of the round sphere in Premoselli--V\'etois \cite{PremoselliVetois4}). In the context of Dirac eigenvalues on closed spin surfaces, from a gap theorem established in Martynyuk \cite{Martynyuk}, the author deduced the optimal lower bound for all positive Dirac eigenvalues on the sphere.

\subsection{Strategy of proofs and structure of the paper}

 The structure of the paper and our strategy of proof are as follows.

In Section \ref{analytictools},
we develop the analytic tools that will be used throughout the paper. In particular, we introduce the notion of a \emph{weighted eigenvalue}  and investigate it in detail.

In Section \ref{ProofTheoMain} we prove Theorems  \ref{theo.main'} and \ref{thmLiYau}. Our proof is very different from analogous results for conformal eigenvalues of the laplacian in \cite{Korevaar,Hassannezhad} because we cannot use test function arguments to obtain lower bounds on eigenvalues. Instead, we obtain these Theorems as the consequence of a more general result, Theorem  \ref{mainLewinSolomyak} below, which provides a general lower bound on renormalised eigenvalues. The proof of Theorem  \ref{mainLewinSolomyak}  is mainly inspired from the proof of  lower bounds for the eigenvalues of the Dirichlet Laplacian in a bounded domain of $\R^n$ given in Li--Yau \cite{LiYau}. The original proof by Li and Yau, however,  does not readily extend to the setting of closed manifolds. We therefore combine their ideas with the more general approach from Levin--Solomyak \cite{LevinSolomyak} that we adapt to our setting. We also estimate in this Section the number of negative eigenvalues of $P_g$ in terms of explicit conformal quantities of $(M,g)$ (this is Theorem \ref{s=1k+} below), a result which is of interest in itself. 

In Section \ref{lieb-thirring} we define finite-rank CLR inequalities for $P_g$ on $M$ and we relate their optimal constants to the minimisation problem of weighted eigenvalues: our main result in this section is Proposition \ref{gen_prop_FGL}, which is strongly inspired from recent results of Frank--Gontier--Lewin \cite{FrankGontierLewin} which we recall. 

 In Section \ref{sec:optCLReigen}, we discuss several properties of  finite-rank CLR constants and  their relations with the existence of extremal metrics for the conformal eigenvalues of the conformal Laplacian. We prove Theorem \ref{theo:super}, discuss the possible values of $\Lambda_\infty(\mS^n)$ and provide new existence results for extremal metrics of conformal eigenvalues under a smallness assumption on $\Lambda_1(M,[g])$ (see Theorem \ref{k<kn} below).

Finally, Appendix \ref{Lambdak:pos} proves a simple positivity result for conformal eigenvalues which is widely used throughout this paper. 

\medskip

\textbf{AI usage disclosure:} At no point in the preparation of this paper (conceptualisation, proof strategy, mathematical arguments, writing or proofreading)  did we use any generative AI tools.

\section{Analytic Preliminaries} \label{analytictools}

This section introduces the functions spaces we will work with as well as the notion of weighted eigenvalue. We will need it to define the CLR invariants in Section \ref{lieb-thirring} below.

\subsection{Functions spaces and weighted norms} \label{ap:1}

Let $(M,g)$ be a closed Riemannian manifold of dimension $n \ge 3$. We let throughout this paper
$$ \Delta_g = - \text{div}_g (\nabla \cdot ) $$
be the Laplace-Beltrami operator. Let $H^1(M)$ be the closure of $C^\infty(M)$ for 
\begin{equation} \label{eq:normeHs}
\Vert u \Vert_{H^1} = \left( \int_M \big|\nabla  u \big|_g^2 dv_g +\int_M u^2 dv_g \right)^{\frac{1}{2}} , \quad u \in C^\infty(M).
\end{equation}
Sobolev embeddings ensure that $H^1(M)$ continuously embeds into $L^{\frac{2n}{n-2}}(M)$. As a consequence, if   $\beta \in L^{\frac{n}{2}}(M)$ and $v \in H^1(M)$, we have $|\beta| v^2 \in L^1(M)$ by H\"older's inequality. For $\beta \in L^{\frac{n}{2}}(M)$, $\beta >0$ a.e., we may thus define for $ u \in H^1(M)$
$$\Vert u \Vert_{H^1_\beta}= \left(\int_M \big|\nabla u \big|_g^2 dv_g +\int_M \beta u^2 dv_g \right)^{\frac{1}{2}} =\left(\int_M u \Delta_g u  +\int_M \beta u^2 dv_g \right)^{\frac{1}{2}}. $$
We will also define
$\Vert u \Vert_{L^2_\beta}^2 = \int_M \beta u^2 dv_g $, which defines a norm in $H^1(M)$. These norms satisfy the following properties: 
\begin{prop}
\label{prop:eqnormscompactness} 
It holds 
\begin{enumerate}
\item For all $\beta \in L^{\frac{n}{2}}(M)$, $\beta >0$ a.e., there exist constants $C_\beta = C(n,g,\beta) >0$ and $\varepsilon_\beta =  \varepsilon(n,g,\beta) >0$ such that for any $\tilde \beta \in L^{\frac{n}{2}}(M), \tilde \beta >0$ a.e. that satisfies $\Vert \beta - \tilde \beta \Vert_{L^{\frac{n}{2}}} \le \ve_\beta$, we have  
$$ C_\beta^{-1} \Vert u \Vert_{H^1} \leq  \Vert u \Vert_{H^1_{\tilde{\beta}}} \leq C_\beta \Vert u \Vert_{H^1} \quad \text{ for all } u \in H^1(M). $$
\item Let $(v_i)_{\geq 0}$ be a sequence that weakly converges to $v$ in $H^1(M)$ and $(\beta_i)_{i\ge0}$ be a sequence of nonnegative functions in $L^{\frac{n}{2}}(M)$. Assume that $\beta_i \to \beta$ in $L^{\frac{n}{2}}(M)$. Then, for every $1 \le q \le 2$,
\begin{equation} \label{eq:cvforte}
\int_{M}  \beta_i |v_i - v|^q  dv_g \to 0 \quad \text{ as } i \to + \infty. 
\end{equation}
\item Let $V \in L^{\frac{n}{2}}(M)$, $T$ be a smooth function in $M$ and let $\beta \in L^{\frac{n}{2}}(M)$, $\beta>0$ a.e., be fixed. Then for all $\ve>0$, there exists $K_\ve = K(\ve, T,V,\beta)$ such that 
$$ \forall v \in H^1(M), \quad \left\vert \int_{M} v(T+V)v dv_g \right\vert \leq \ve \int_M v \Delta_g v dv_g + K_\ve \int_M \beta v^2 dv_g. $$
\end{enumerate}
\end{prop}

\begin{proof}
Points (1) and (2) were proven  in \cite[Proposition 2.1]{HumbertPetridesPremoselli}. 
If $V \in L^{\frac{n}{2}}(M)$ is a non-zero function we now prove that for any $\ve>0$ there exists $K_\ve = K(\ve, V,\beta)$ such that 
$$ \int_M |V| v^2 dv_g  \leq \ve \int_M v \Delta_g v dv_g + K_\ve \int_M \beta v^2 dv_g \quad \text{ for every } v \in H^1(M).$$
Indeed, assume that this property is not satisfied: then there exists $\ve_0 >0$ and a sequence $(v_k)_{k\ge0}$ in $H^1(M)$ satisfying $\int_M |V| v_k^2 dv_g = 1$ and $\ve_0 \int_M v_k \Delta_g  v_k dv_g + k \int_M \beta v_k^2 dv_g \le 1$ for $k \ge 1$. Using (1), $(v_k)_{k \ge0}$ is bounded in $H^1(M)$. Since $\int_{M} \beta v_k^2 dv_g \le \frac{1}{k}$, if $v $ denotes its weak limit we deduce from (2) and since $\beta >0$ a.e. that $v=0$. But then (2) again implies that $\int_M |V| v_k^2 dv_g \to 0$, a contradiction. 
\end{proof}

\subsection{Weighted eigenvalues and eigenfunctions} \label{ap:2}

In the following we will let $P_0$ be a self-adjoint linear differential operator $P_0 = \Delta_g + T$, where $T$ is a smooth function.  We let $V \in L^{\frac{n}{2}}(M)$ be fixed and we define
$$P=P_0+ V.$$
 We also let $\beta \in L^{\frac{n}{2}}(M)$, $\beta>0$ a.e., and we define 
$$ L^2(\beta dv_g) = \Big \{ u: M \to \R \text{ measurable s.t. } \int_M \beta u^2 dv_g < + \infty \Big \},$$
that we endow with the norm $\Vert \cdot \Vert_{L^2_\beta}$. Sobolev's embeddings ensure that $H^1(M) \subset L^2(\beta dv_g)$. Since $M$ is closed, we recall that the spectrum of $P$ consists in a non-decreasing sequence of eigenvalues that diverges to $+ \infty$. In this subsection we define eigenvalues of $P$ over the weighted space $L^2(\beta dv_g)$ and investigate their properties.  We let for every $u \in H^1(M)$, $u \not \equiv 0$,
\begin{equation*}
\mathcal{R}_{P,\beta}(u):= \frac{\int_M u P u dv_g}{\int_M \beta u^2 dv_g}
\end{equation*} 
and define a family 
$(\mu_k(P, \beta))_{k \geq 1}$ of real numbers as follows: for $k \ge 1$,
\begin{equation} \label{def:eigenvalues}
\mu_k(P,\beta) = \inf_{H \in \mathcal{G}_k(H^1(M)) } \max_{u \in H \setminus \{0\} } \mathcal{R}_{P,\beta}(u),
\end{equation}
where $\mathcal{G}_k(H^1(M))$ is the set of $k$-dimensional vector subspaces of $ H^1(M)$. Then, we have the following result 

\begin{prop} \label{prop:spectraltheorem}
There is a Hilbert basis $(\psi_k)_{k\geq 1}$ of $L^2(\beta dv_g)$ such that for any $k \ge 1$, $\psi_k \in H^1(M)$ and
\begin{equation} \label{eigen_pbl}
 P\psi_k  = \mu_k(P,\beta) \beta \psi_k \quad \text{ in } M.
 \end{equation}
Moreover, $(\mu_k(P,\beta))_{k \ge1}$ is non-decreasing, $\mu_k(P,\beta) \to +\infty$ as $ k \to + \infty$ and, for any $k\geq 1$, $\{ i \ge 1 \text{ s.t. } \mu_i(P,\beta)= \mu_k(P ,\beta) \}$ is finite.
\end{prop}
The family $(\mu_k(P, \beta))_{k \geq 1}$ is referred to as the family of weighted (or generalised) eigenvalues of $P$ with respect to the weight $\beta$. 

\begin{proof}
We apply Proposition  \ref{prop:eqnormscompactness} (3) to $P = P_0+ V$ and $\ve = \frac{1}{2}$: this gives a positive constant $K_\beta$ such that for every $u \in H^1(M)$,
\begin{equation} \label{eq:ineqprop(3)} 
\left\vert \int_{M} v Pv dv_g - \int_M v \Delta_g  v  dv_g \right\vert \leq \frac{1}{2} \int_M v \Delta_g v  dv_g + K_{\beta} \int_M \beta v^2 dv_g.\end{equation}
Let $\Lambda_\beta = K_\beta +1 $. For $\vp \in H^1(M)$, we define
$$ N_{\beta}(\vp) = \left( \int_M \vp P \vp dv_g + \Lambda_{\beta} \int_M  \beta \vp^2 dv_g  \right)^{\frac12}.$$
By Proposition \ref{prop:eqnormscompactness} (1), together with \eqref{eq:ineqprop(3)}, $N_\beta$ is a norm on $H^1(M)$ that is equivalent to $\Vert \cdot \Vert_{H^1}$. By Proposition \ref{prop:eqnormscompactness} (2), the embedding $ (H^1(M), N_{\beta})  \subset \left(L^2(\beta dv_g), \Vert \cdot \Vert_{L^2_\beta}\right) $ is compact. Observe that \eqref{eq:ineqprop(3)} ensures that $P +  \Lambda_\beta  \beta: H^1(M) \to H^{-1}(M)$ is invertible (we endow $H^{-1}(M)$ with the dual norm to $N_\beta$, which is equivalent to the dual norm to $\Vert \cdot \Vert_{H^1}$). If $v \in L^2(\beta dv_g)$ we have $\beta v \in L^{\frac{2n}{n+2}}(M) \subseteq H^{-1}(M)$ and we may thus define
$$Lv  = \big( P + \Lambda_\beta  \beta \big)^{-1}( \beta v) \in L^2(\beta dv_g),$$
which is a compact operator. It is also easily seen that $L$ is self-adjoint over $L^2(\beta dv_g)$ for the scalar product associated to $\Vert \cdot \Vert_{L^2_\beta}
$. Proposition \ref{prop:spectraltheorem} then follows from the spectral theorem applied to $L$ and from the min-max characterisation of the eigenvalues over $L^2(\beta dv_g)$ (for more details we refer to  \cite[Proposition 3.1]{HumbertPetridesPremoselli}).

\end{proof} 

\begin{rem}If we assume that $V \equiv 0$, that $P_0=P_g$ is the conformal laplacian and that $\beta$ is a smooth positive function, then $P = P_g$ and Proposition \ref{prop:spectraltheorem} can be viewed as a direct consequence of the conformal covariance of $P_g$. Indeed, by \eqref{conf:inv}, $(\psi_k)_{k \ge 1}$ is the Hilbert basis given by Proposition \ref{prop:spectraltheorem} for $P = P_g$ if and only if $\big( \beta^{-\frac{n-2}{4}} \psi_k \big)_{k \ge 1}$ is a Hilbert basis in $L^2(dv_{\beta g})$ of eigenfunctions of $P_{\beta g}$, and then 
$$ \mu_k ( P_g, \beta ) = \mu_k \big( P_{\beta g}, 1 \big). $$
In particular, it follows from \eqref{defLambdak} that 
\begin{equation} \label{deflak}
\Lambda_k(M,[g]) = \inf_{\beta \in C^\infty(M), \beta >0}  \mu_k ( P_g, \beta ) \| \beta\|_{L^\frac{n}{2}}. 
\end{equation}
\end{rem}

We conclude this section by proving a semi-continuity result for weighted eigenvalues: 

\begin{prop} \label{prop:semicontinuite}
Let $P_0 = \Delta_g + T$, where $T$ is a smooth function. Let $(\beta_i)_{i \ge 0}$ be a sequence of nonzero functions in $L^{\frac{n}{2}}(M)$ which are positive a.e. in $M$, and assume that $\beta_i$ converges in $L^{\frac{n}{2}}(M)$ to some function $\beta$ satisfying  $\beta >0$ a.e. in $M$. Then, for every fixed $k \ge 1$, 
\begin{equation} \label{semi:C0:1}
\limsup_{i \to + \infty} \mu_k(P_0, \beta_i) \le \mu_k(P_0, \beta).
\end{equation}
\end{prop}

\begin{proof}
 Let $\epsilon>0$. By  \eqref{def:eigenvalues} there is a $k$-dimensional subspace $V \subset H^1(M)$ such that
$$\max_{v\in V\setminus \{0\}} \mathcal{R}_{P_0, \beta}(v) \leq \mu_k(P_0, \beta) +\epsilon .$$
We claim that 
\begin{equation} \label{eq:upper1}
 \sup_{v \in V \backslash \{0\}, \int_M \beta v^2 dv_g = 1 } \left\vert \int_M \beta_i v^2 dv_g  - 1 \right\vert = o(1) 
 \end{equation}
as $i \to + \infty$. Let indeed $(v_j)_{1 \le j \le k} \subset H^1(M)$ be a generating family of $V$ such that 
$\int_M \beta  v_j  v_\ell = \delta_{j\ell}$ for  all  $1 \le j, \ell \le k$. We then have 
$$\begin{aligned}
\int_M \beta_i  v_j  v_\ell = \delta_{j\ell}  +  \int_M (\beta_i- \beta) v_j v_\ell dv_g ,  \\
\end{aligned} $$ 
and by H\"older and Sobolev inequalities 
$$ \begin{aligned}
\left|  \int_M (\beta_i- \beta) v_j v_\ell dv_g \right| &  \le \Vert \beta_i - \beta \Vert_{L^{\frac{n}{2}}} \Vert v_j \Vert_{L^\frac{2n}{n-2}} \Vert v_\ell \Vert_{L^\frac{2n}{n-2}} 
= o(1)
\end{aligned} $$ 
as $i \to + \infty$. As a consequence, 
$$\begin{aligned}
\int_M \beta_i v_j v_\ell dv_g  = \delta_{j\ell} + o(1)  
\end{aligned} $$ 
as $i \to + \infty$ for all fixed $1 \le j,\ell \le k$. If $v \in V \backslash \{0\}$ satisfies $\int_M \beta v^2 dv_g = 1$ we can write it as $v = \sum_{j=1}^m \alpha_j v_j$ with $\sum_{j=1}^m \alpha_j^2 = 1$, and \eqref{eq:upper1} follows.  Using \eqref{eq:upper1} we then obtain that, for $i$ large enough, 
$$\begin{aligned}
 \mu_k(P_0, \beta_i) \leq \max_{v\in V\setminus \{0\}}  \mathcal{R}_{P_0,\beta_i}(v)  &\le (1+o(1))\max_{v\in V\setminus \{0\}} \mathcal{R}_{P_0,\beta}(v) \\
 &\le \mu_k(P_0, \beta) +\epsilon + o(1). 
 \end{aligned} $$ 
 Letting $i\to +\infty$ and then $\epsilon \to 0$ proves \eqref{semi:C0:1}. 
\end{proof}

\section{Lower bounds for conformal eigenvalues } \label{ProofTheoMain}

In this section we prove Theorems \ref{theo.main'} and \ref{thmLiYau}. They are obtained from two slightly more general results (Theorems \ref{mainLewinSolomyak} and   \ref{theo:main:bis} below, which respectively cover the coercive and general case), which prove lower bound for renormalised weighted eigenvalues of a general operator $P$. We also obtain an upper bound on the conformal invariant $k_+$ given by \eqref{def:kplus}.

\subsection{Lower bounds for renormalised weighted eigenvalues of coercive operators} \label{LiYauresult} \label{coercivethm}
Let $(M, g)$ be a closed Riemannian manifold of dimension $n\geq 3$, and let us consider an operator of the type:
\[ P = \Delta_g + T \quad \text{where } T \in C^\infty(M) \hbox{ and } T >0, \]
so that $P$ is coercive in $H^1(M)$. We let $\beta \in L^{\frac{n}{2}}(M)$ and assume that $\beta > 0$ almost everywhere in $M$. We use the notations of Proposition \ref{prop:spectraltheorem}:
there is a discrete sequence of eigenvalues 
$(\mu_k(P,\beta))_{k \ge 1}$
associated with a famlily $(\psi_k)_{k \ge1}$ of eigenfunctions in $H^1(M)$ satisfying 
\begin{equation} \label{defpsii}
P \psi_k = \mu_k(P,\beta) \beta \psi_k \quad \text{ in } M
\end{equation}
and the normalisation assumption
\begin{equation} \label{normalisation}
\int_M \beta \psi_k \psi_\ell dv_g = \delta_{k\ell}.
\end{equation}
Since $P$ is coercive, there exists a constant $K$  such that for all $u \in C^{\infty}(M)$
\begin{equation} \label{KV}
\left( \int_M |u|^{\frac{2n}{n-2}} dv_g \right)^{\frac{n-2}{n}} \leq K  \int_M u Pu dv_g .
\end{equation}
Observe that, by definition of $\mu_k(P, \beta)$, the quantity $\mu_k(P,\beta) \| \beta\|_{L^{\frac{n}{2}}} $ is invariant up to replacing $\beta$ by $\alpha \beta$ with $\alpha \in (0, + \infty)$. We refer to this quantity as to the renormalised $k$-th weighted eigenvalue. Our first results provides a uniform bound from below on the $k$-th renormalised weighted eigenvalue of $P$:
\begin{theo} \label{mainLewinSolomyak}
Let $\beta \in L^{\frac{n}{2}}(M)$, $\beta >0$ a.e. in $M$. Then  
\begin{equation} \label{inLiYau}
\mu_k(P,\beta) \| \beta\|_{L^{\frac{n}{2}}} \geq  e^{-1} K^{-1} k^{\frac{2}{n}} .
\end{equation} 
\end{theo}
The proof of Theorem \ref{mainLewinSolomyak} follows from an adaptation of the arguments in Levin--Solomyak \cite{LevinSolomyak} and Li--Yau \cite{LiYau} to our setting. First, every function $\beta \in L^{\frac{n}{2}}(M)$, $\beta >0$ a.e. in $M$, is the limit in $L^{\frac{n}{2}}(M)$ of a sequence of smooth and positive functions in $M$ and by \eqref{semi:C0:1} we thus just need to prove \eqref{inLiYau} when $\beta$ is a smooth positive function in $M$. Without loss of generality, we will also assume that 
 \begin{equation} \label{normbeta}
 \int_M \beta^{\frac{n}{2}} dv_g =1.
 \end{equation}
From now on, for $i \ge 1$ we will write $\mu_i$ for $\mu_i(P,\beta)$ for simplicity. Since $\beta$ is smooth, \eqref{eigen_pbl} ensures that every $\psi_i$ is smooth. For $t >0$ and $x,y \in M$ we define 
\[ H(x, y, t) = \sum_{i \ge 1} e^{-t\mu_i} \psi_i(x) \psi_i(y). \]
This is the Schwartz kernel of the semigroup $e^{-t P}$ in $L^2(\beta dv_g)$, and since $P$ is coercive (and thus $\mu_1 >0$) it is well-known that $H$ defines a smooth function in $(0, + \infty) \times M^2$. We first prove the following technical result: 
\begin{lemme}  \label{H>0}
For every $t >0$ and $(x,y) \in M^2$ we have $H(x,y,t) \ge 0$.
\end{lemme}
\begin{proof}
For $t >0$ and $f \in C^\infty(M)$, $f \ge 0$ a.e. in $M$, we define 
$$v(x,t):= \int_M H(x,\cdot,t) f \beta dv_g \geq 0.$$
To prove Lemma \ref{H>0} it is enough to prove that $v(\cdot,t) \ge 0$ in $M$. First, since $H$ is smooth in $(0, + \infty) \times M^2$, $v$ is smooth in $(0, + \infty) \times M$ and we may define $m(t) = \min_{x \in M} v(x,t)$. We write $f =\sum_{i \geq 1} a_i \psi_i$ in $L^2(M)$. Since $f$ and $\beta$ are smooth and since $\psi_i$ satisfies \eqref{defpsii}, standard elliptic regularity theory shows that, as $i \to + \infty$,  $a_i$ decays faster than every inverse power of $\mu_i$ and, as a consequence, that the sum $f = \sum_{i \geq 1} a_i \psi_i$ also converges in $C^\ell(M)$ for every $\ell \ge 1$. Using \eqref{normalisation} we then have $v(x,t)= \sum_{i \geq 1} e^{-t \mu_i}a_i \psi_i(x)$ for every $t >0$, and it is then easily seen that $v(\cdot,t) \to f$ in $C^2(M)$ as $t \to 0$. As a consequence, 
$$m(0) = \min_M f \geq0.$$ 
Clearly $\lim_{t \to + \infty} \|v(x,t)\|_{L^\infty}=0$ and thus  $\lim_{t \to + \infty} m(t)=0$. We proceed by contradiction and assume that there exist $(x,t)$ such that $v(x,t) <0$. Then $m$ admits a negative minimum at some $t_0>0$. Let $x_0 \in M$ be such that $v(x_0,t_0) = m(t_0) <0$. By definition, $H$ satisfies 
\begin{equation} \label{eq:H}
 PH(\cdot, y, t) = \sum_{i \ge 1} \mu_i e^{-t \mu_i} \psi_i(y) \beta \psi_i \quad \text{ in } M 
 \end{equation}
for every $t >0$ and $y \in M$. Integrating the latter in $y$ against $\beta f$ then shows that $v$ satisfies the equation  
\begin{equation} \label{eq:v}
(Pv)(x,t) = - \beta(x) \partial_t v(x,t).
\end{equation}
Since  $P=\Delta_g +T$ with $T >0$ and since $v(\cdot, t_0)$ has a negative minimum point at $x_0$ we have $(Pv)(x_0,t_0) <0$. But by definition of $t_0$ we have $\partial_t v(x_0,t_0) = 0$, which is a contradiction. This proves Lemma \ref{H>0}.
\end{proof}

We are now in position to prove Theorem \ref{mainLewinSolomyak}.
\begin{proof}[Proof of Theorem \ref{mainLewinSolomyak}]
For $t \ge 0$ we define: 
\[
\begin{aligned} 
h(t)& = \iint_{M \times M} H(x, y, t)^2 \beta(x) \beta(y) \, dv_g(x) \, dv_g(y) \\
 &= \iint_{M \times M} \left( \sum_{i,j \geq 1} e^{-t(\mu_i + \mu_j)} \psi_i(x) \psi_i(y) \psi_j(x) \psi_j(y) \right) \beta(x) \beta(y) \, dv_g(x) \, dv_g(y) .
 \end{aligned} \]
Since if $i \neq j$, $\int_M \beta \psi_i \psi_j dv_g= 0$ by \eqref{normalisation}, we get:
\[ h(t) = \sum_{i \ge 1}  e^{-2t\mu_i} \left( \int_M \beta(x) \psi_i^2(x) dv_g(x) \right)^2 \] 
so that using again \eqref{normalisation} we finally obtain that
\begin{equation} \label{h(t)}
h(t) = \sum_{i \geq 1} e^{-2t\mu_i}. 
\end{equation}
The weighted eigenvalues $(\mu_i)_{i \ge1}$ of $P$ are obtained as the eigenvalues of a self-adjoint operator in $L^2(\beta dv_g)$ (see the proof of Proposition \ref{prop:spectraltheorem}) and they thus obey the standard Weyl law (see for instance H\"ormander \cite{HormanderVolume3}): there  
there exists $c>0$ such that  $\mu_i \sim c  i^{2/n}$ as $i \to + \infty$. Thus the series defining $h$ in \eqref{h(t)}, as well as its derivatives, converge in $C^0_{loc}((0, +\infty))$, and we have 
\begin{equation} \label{h'(t)}
h'(t) = -2 \sum_{i \geq 1} \mu_i e^{-2t\mu_i} \quad \text{ for } t >0. 
\end{equation}
In the following, for a function $\varphi \in H^1(M)$, we define 
$$Q(\varphi) = \int_M \varphi P\varphi  dv_g,$$
and we denote by $H_{(x, t)}$ the function $M \ni y \mapsto H(x, y, t)$. By \eqref{defpsii}, \eqref{eq:H} and since $H$ is symmetric in $x$ and $y$ we have 
\[ Q(H_{(x, t)}) = \int_M \beta \left( \sum_{i \ge 1} \mu_i e^{-\mu_i t} \psi_i(x) \psi_i \right) \left( \sum_{j \ge 1} e^{-t\mu_j} \psi_j(x) \psi_j \right) dv_g . \]
Using \eqref{normalisation} we obtain as before that 
\[ Q(H_{(x, t)}) = \sum_{i \ge 1} \mu_{i} e^{-2t\mu_i}  \psi_i(x)^2 \]
and thus:
\[ \int_M Q(H_{(x, t)}) \beta(x) dv_g(x) = \sum_{i \ge 1} \mu_i e^{-2t\mu_i} .\]
Together with \eqref{h'(t)} this shows that
\begin{equation} \label{eq:sansnom}
\int_M Q(H_{(x, t)}) \beta(x)dv_g(x) = -\frac{h'(t)}{2}.
\end{equation}
Lemma \ref{H>0} allows us to write, using first H\"older inequality and then inequality  \eqref{KV}:
\begin{equation}  \label{eqh}
\begin{aligned}
\int_M H_{(x, t)}^2 \beta \, dv_g  &  = \int_M \left[ H^{\frac{2n}{n+2}}_{(x, t)} \right] \left[ H^{\frac{4}{n+2}}_{(x, t)} \beta \right] \, dv_g \\
& \le \left( \int_M H_{(x, t)}^{\frac{2n}{n-2}} dv_g\right)^{\frac{n-2}{n+2}} \left( \int_M H_{(x, t)} \beta^{\frac{n+2}{4}} dv_g \right)^{\frac{4}{n+2}} \\ 
& \le \left[ K Q(H_{(x, t)}) \right]^{\frac{n}{n+2}} \left( \int_M H_{(x, t)} \beta^{\frac{n+2}{4}}  dv_g \right)^{\frac{4}{n+2}}. 
\end{aligned} \end{equation}
We multiply \eqref{eqh} by $\beta(x)$ and integrate over $x$. We obtain $h(t)$ in the left hand side by definition while the right-hand side becomes, by writing $\beta(x) = \beta(x)^{\frac{n}{n+2}} \beta(x)^{\frac{2}{n+2}}$, using H\"older inequality and finally using \eqref{eq:sansnom}:
\[\begin{aligned}
&  \int_M \left[ K Q(H_{(x, t)}) \beta(x) \right]^{\frac{n}{n+2}}   \left( \beta(x)^{\frac{1}{2}}  \int_M H_{(x, t)} \beta^{\frac{n+2}{4}}\, dv_g \right)^{\frac{4}{n+2}} dv_g(x) \\
&  \le \left( K \int_M Q(H_{(x, t)}) \beta(x) \, dv_g(x) \right)^{\frac{n}{n+2}}  J(t)^{\frac{2}{n+2}}= \left[ -\frac{ K }{2} h'(t)\right]^{\frac{n}{n+2}}  J(t)^{\frac{2}{n+2}},
 \end{aligned}
 \]
where we have let
$$J(t) = \int_M \beta(x) \left( \int_M H_{(x, t)} \beta^{\frac{n+2}{4}}\, dv_g \right)^2 dv_g(x).$$
Hence, using \eqref{eqh}, we obtain after  multiplication by $\beta(x)$ and integration over $M$ (in the variable $x$) that Equation (\ref{eqh}) becomes 
\begin{equation} \label{ineqdiffh}
h(t)  \leq  \left[ - \frac{K}{2} h'(t) \right]^{q} J(t)^{1-q}, 
\end{equation} 
with $q= \frac{n}{n+2}$. Notice that we can rewrite $J$ as
$$J(t) = \int_M \beta(x) v(x,t)^2 dv_g(x),$$
where 
$$v(x,t) =  \int_M H_{(x, t)} \beta(y)^{1 + \frac{n-2}{4}}\, dv_g(y).$$ 
Since $\beta$ is smooth, the arguments in the proof of Lemma \ref{H>0} show that $v$ is smooth and satisfies $Pv(\cdot, t) = - \beta \partial_t v(\cdot, t) $ in $M$ by \eqref{eq:v}. As a consequence, for every $t >0$ we have 
$$J'(t)    = - 2 \int_M v(\cdot, t) P v (\cdot, t) dv_g \le 0$$ 
since $P$ is coercive. Thus for all $t >0$ 
$$ J(t) \leq J(0) = \int_M \beta^{\frac{n}{2}} dv_g=1.$$
We used here that $v(\cdot, 0) = \beta^{\frac{n-2}{2}}$, which again follows from the arguments in the proof of Lemma \ref{H>0}. Coming back to \eqref{ineqdiffh} we now obtain:
$$-h'(t) h(t)^{-\frac{1}{q}} = \frac{q }{(1-q)}\left( h^{\frac{q-1}{q}} \right)'(t)  \geq \frac{2}{K}. $$
Using the definition of $q$, we obtain that for all $t>0$
\begin{equation} \label{ineqdiffh2}
 \left( h^{-\frac{2}{n}}  \right)'(t) \geq 
  \frac{4}{n K}.
\end{equation}
Equation \eqref{h(t)} implies that $\lim_{t \to 0} h(t) = +\infty$. Using the convention $h(0)^{-\frac{2}{n}}=0$ we may thus integrate \eqref{ineqdiffh2} between $0$ and $\frac{n}{4} \mu_k^{-1}$ to get
\begin{equation} \label{ineqh}
 h\left( \frac{n}{4} \mu_k^{-1} \right)^{- \frac{2}{n}}  \geq K^{-1} \mu_k^{-1}. 
\end{equation}
When $i \leq k$, we have $\mu_i \le \mu_k$ and thus $e^{-2 \mu_i \left(\frac{n}{4} \mu_k^{-1} \right)} \geq e^{- \frac{n}{2}}$. Using $\eqref{h(t)}$, we obtain 
$$ \left( h\left( \frac{n}{4}  \mu_k^{-1} \right) \right)^{-\frac{2}{n}} 
\leq \left( \sum_{i=1}^k e^{- \frac{n}{2}} \right)^{-\frac{2}{n}} = k^{-\frac{2}{n}} e.$$
Plugging this last estimate into \eqref{ineqh} gives  
$$k^{-\frac{2}{n}} e  \geq \mu_k^{-1} K^{-1},$$ 
which proves  Theorem \ref{mainLewinSolomyak}.
\end{proof}

With Theorem \ref{mainLewinSolomyak} we may now easily prove Theorem \ref{thmLiYau}:

\begin{proof}[Proof of Theorem \ref{thmLiYau}] 
Assume that $P_g$ is coercive. Without loss of generality, and up to replacing $g$ by another metric in $[g]$, we can assume that $g$ has  positive scalar curvature and thus that $P=P_g$ is of the form $\Delta_g + T$, with $T = \frac{n-2}{4(n-1)} \text{Scal}_g >0$. (This does not require the resolution of the Yamabe problem: for instance, simply replace  $g$ by $\vp^{\frac{4}{n-2}}g$, where $\vp$ is the first eigenfunction of $P_g$ and use \eqref{conf:inv}). Since $P_g$ is coercive, we proved in \cite[Proposition 4.8]{HumbertPetridesPremoselli} that $\Lambda_1(M,[g])$ coincides with the Yamabe invariant of $(M,[g])$, precisely
\begin{equation} \label{yamabe:coercif}
\Lambda_1(M,[g]) = \inf_{u \in H^1(M) \backslash \{0\}} \frac{\int_M u P_g u dv_g }{\left( \int_M |u|^{\frac{2n}{n-2}} dv_g \right)}. 
\end{equation}
In particular, \eqref{KV} is satisfied with $K = \Lambda_1(M,[g])^{-1}$. Theorem \ref{thmLiYau} now follows from \eqref{deflak} and \eqref{inLiYau} with this value of $K$. 
\end{proof}

We recall the definition of the Yamabe invariant of $(M,[g])$ in general:
\begin{equation} \label{def:yamabe}
Y(M,[g]) = \inf_{h \in [g]}  \frac{n-2}{4(n-1)} \Vol(M,h)^{ - \frac{n-2}{n}} \int_M \text{Scal}_h dv_h.
\end{equation}
In the case where $(M,g)$ is of positive Yamabe type, that is when $P_g$ is coercive, we have $Y(M,[g]) = \Lambda_1(M,[g])$ as explained in \eqref{yamabe:coercif}. If $P_g$ has negative eigenvalues, however, this equality does not hold true anymore. In the case where $(M,g)$ is conformally equivalent to the round sphere $(\mathbb{S}^n, g_0)$, the invariant $\Lambda_1(\mathbb{S}^n)$ given by \eqref{defLambdak} is related to the best constant in Sobolev's embedding $\dot{H}^1(\R^n) \subset L^{\frac{2n}{n-2}}(\R^n)$ that we call $K_n$ and which satisfies $K_n^{-2}=\La_1(\mS^n)$: we indeed have 
 \begin{equation} \label{optimal:constant}
\begin{aligned} \Lambda_1(\mathbb{S}^n)  = K_n^{-2} & = \inf_{u \in C^\infty_c(\R^n) \backslash \{0\}} \frac{\int_{\R^n} u \Delta_\xi  u  dv_{\xi}}{\left(\int_{\R^n} |u|^{\frac{2n}{n-2}} dv_{\xi} \right)^{\frac{n-2}{n}}} \\
& = \inf_{u \in C^\infty(\mathbb{S}^n) \backslash \{0\}} \frac{\int_{\mathbb{S}^n} u P_{g_0} u dv_{g_0}}{\left(\int_{\mathbb{S}^n} |u|^{\frac{2n}{n-2}} dv_{g_0} \right)^{\frac{n-2}{n}}},
\end{aligned} 
 \end{equation}
 where $\xi$ is the Euclidean metric in $\R^n$. This simply follows from the conformal covariance of $P_{g_0}$ and the covariance of the critical norms via the stereographic projection and is for instance proven in \cite[Proposition 4.8 and equation (4.34)]{HumbertPetridesPremoselli}. We will use this observation later on.

\subsection{Lower bounds for renormalised weighted eigenvalues of general operators} \label{ABthm}
We let $(M,g)$ be a closed Riemannian manifold of dimension $n \ge 3$ and we again consider an operator of the type:
\[ P_0 = \Delta_g + T \quad \text{where } T \in C^\infty(M) ,\]
which is not assumed to be coercive this time. Let $\beta \in L^{\frac{n}{2}}(M)$ and assume that $\beta > 0$ almost everywhere. We use again the notations of Proposition \ref{prop:spectraltheorem}. Notice that for every $k \ge 1$ and by definition, the \emph{sign} of $\mu_k(P_0, \beta)$ is independent of $\beta$. We may thus let 
 \begin{equation} \label{def:kstar}
 k_* = k_*(P_0) =  \min \Big \{ k \ge 1 \text{ s.t. }  \mu_k(P_0, 1) >0 \Big \},
 \end{equation}  which only depends on $P_0$. For $k \ge k_*$ we thus have $\mu_k(P_0, \beta) >0$ for every $\beta \in L^{\frac{n}{2}}(M), \beta >0$ a.e., and we define 
\begin{equation} \label{def:Lambdak}
\Lambda_k( P_0) = \inf_{\beta \in L^{\frac{n}{2}}(M), \beta >0} \mu_k(P_0,\beta) \|\beta\|_{L^{\frac{n}{2}}}.
\end{equation}
An important observation is that $\Lambda_{k_*}(P_0) >0$, and hence $\Lambda_k(P_0) >0$ for every $k \ge k_*$. We prove this in Lemma \ref{Lambdak:positif} below. We will only be interested in positive eigenvalues of $P_0$. Note however that if $\mu_k(P_0,1) <0$, $\Lambda_k(P_0)$ as in \eqref{def:Lambdak} is likely to be equal to $-\infty$ (when $P_0 = P_g$ this is proven in \cite[Proposition 4.3]{HumbertPetridesPremoselli}). The main result of this subsection is the following bound from below on $\Lambda_k(P_0)$ when $k \ge k_*$: 
\begin{theo} \label{theo:main:bis}
Let $P_0= \Delta_g + T$ where $T$ is a smooth function. We assume that there exist positive constants $A, B$ such that for every $u \in H^1(M)$ 
\begin{equation} \label{SobAB'}
\left(\int_M |u|^{\frac{2n}{n-2}} dv_g\right)^{\frac{n-2}{n}} \leq A \int_M u P_0 u dv_g + B \int_M u^2 dv_g
\end{equation}
holds, and that $B + A T(x) >0$ for every $x \in M$. Then, for every $k \ge k_*$, 
\begin{equation} \label{low_b_la}
\Lambda_k(P_0) \geq  A^{-1}\left( e^{-1} k^{\frac{2}{n}} - B \Vol(M,g)^{\frac{2}{n}} \right).
\end{equation}
Furthermore, it holds that 
\begin{equation} \label{est:kstar}
k_* \leq (e B)^{\frac{n}{2}} \Vol(M,g)+1.
\end{equation}
\end{theo}

\begin{proof}
We define 
$$P=P_0 + \Theta,  \quad \text{ where }  \Theta= \frac{B}{A}$$
and $A,B$ are the constants arising in \eqref{SobAB'}. Then for every $u \in H^1(M)$ we have
$$\left( \int_M |u|^{\frac{2n}{n-2}} dv_g \right)^{\frac{n-2}{n}} \leq A \int_M u P u dv_g, $$
so that $P$ is coercive and $P = \Delta_g + \tilde{T}$, where $\tilde{T} = T + \frac{B}{A}$ is positive and smooth by assumption. We may thus apply Theorem \ref{mainLewinSolomyak} to $P$, which shows that 
\begin{equation} \label{ineqLamP}
k^{- \frac{2}{n}}\Lambda_k(P) \geq e^{-1} A^{-1}
\end{equation} 
for every $k \ge 1$.
Let $\ve >0$ be fixed. From the definition \eqref{def:Lambdak} of $\Lambda_k(P_0)$ we can choose $\beta \in L^{\frac{n}{2}}(M)$, $\beta >0$ a.e. with $\Vert \beta \Vert_{L^{\frac{n}{2}}} =1$, and a linear subspace $V \in \mathcal{G}_k(H^1(M))$ such that for every $v \in V$,
\begin{equation} \label{Fpg} 
\int_M v P_0 v dv_g  \leq (\Lambda_k(P_0) + \ve)  \int_M \beta v^2 dv_g
\end{equation}
holds. We now define 
$$ \beta' :=  \beta + \frac{\Theta}{\Lambda_k(P_0) + \ve}$$
and we use $\beta'$ and $V$ as test-objects in the definition of $\Lambda_k(P)$: by \eqref{def:Lambdak} we have 
\begin{equation} \label{laPleq}
\Lambda_k(P) \leq \max_{v \in V \backslash \{0\} } \mathcal{R}_{P, \beta' } (v) \| \beta'\|_{L^{\frac{n}{2}}},
\end{equation}
where $\mathcal{R}_{P, \beta' } $ is defined shortly before \eqref{def:eigenvalues}. By Minkowski inequality 
\begin{equation} \label{mink}
\| \beta' \|_{L^{\frac{n}{2}}} 
 \leq 1 + \frac{\Theta}{\Lambda_k(P_0) + \ve}  \Vol_g(M)^{\frac{2}{n}}.
\end{equation}
Using the definition of $\mathcal{R}_{P, \beta'} (v)$ and \eqref{Fpg} we obtain, for every $v \in V \setminus \{0 \}$,
    $$ \mathcal{R}_{P, \beta' } (v)  \leq \frac{(\Lambda_k(P_0) + \ve) \int_M \beta v^2 dv_g +  \Theta \int_M v^2 dv_g  }{ \int_M (\beta+ \frac{\Theta}{\Lambda_k(P_0) + \ve} )v^2 dv_g} \leq \Lambda_k(P_0) + \ve.$$
Plugging the latter and \eqref{mink} into (\ref{laPleq}) gives
$$
\Lambda_k(P) \leq  \Lambda_k(P_0) + \ve  + \Theta   \Vol_g(M)^{\frac{2}{n}}.
$$
Letting $\ve \to 0$ and recalling the definition of $\Theta$, we finally obtain
$$ \Lambda_k(P) \leq  \Lambda_k(P_0) + \frac{B}{A}  \Vol_g(M)^{\frac{2}{n}}.$$
Together with \eqref{ineqLamP}, we get the desired lower bound for $\Lambda_k(P_0)$. \\

We now assume that $k < k_*$. This means that there exists a vector space $H \subset H ^1(M)$ of dimension $k$ such that for all $u \in H$, 
$$\int_M u P_0(u) dv_g \leq 0.$$  
Setting $\beta=1$ in the definition (\ref{def:Lambdak}) of $\Lambda_k(P)$ we obtain that
$$\Lambda_k(P) \leq \max_{u \in H \backslash \{0\}} \frac{\int_M u P_0 (u) dv_g + \frac{B}{A} \int_M u^2 dv_g}{\int_M u^2 dv_g} \Vol(M,g)^{\frac{2}{n}} \leq \frac{B}{A}\Vol(M,g)^{\frac{2}{n}} .$$ 
By (\ref{ineqLamP}), we obtain that 
$$e^{-1} A^{-1} k^{\frac{2}{n}} \leq   \frac{B}{A}\Vol(M,g)^{\frac{2}{n}} \quad  \text{ and thus } \quad k \le (eB)^{\frac{n}{2}} \Vol(M,g). $$
We have thus proved by contrapositive that 
$$k > (eB)^{\frac{n}{2}} \Vol(M,g) \Rightarrow k \geq k_*.$$
Applying this to $k=[(eB)^{\frac{n}{2}} \Vol(M,g)]+1 $, where $[\cdot]$ denotes the integer part, we get that 
$ k_* \le (eB)^{\frac{n}{2}}\Vol(M,g)  +1$, which ends the proof of Theorem \ref{theo:main:bis}.
\end{proof}

\subsection{Sharp Sobolev inequalities and Proof of Theorem \ref{theo.main'}} \label{lower_bounds_la}

An important special case  of \eqref{def:Lambdak} consists in taking  $P_0=  P_g$ be the conformal laplacian.  In this case $k_*(P_g) = k_+$, where $k_+$ is defined in \eqref{def:kplus}, and the semi-continuity of Proposition \ref{prop:semicontinuite} shows that 
\begin{equation} \label{egalite:invariants}
\Lambda_k(P_g) = \Lambda_k(M,[g])
\end{equation}
where $\Lambda_k(M,[g])$ is given by \eqref{defLambdak}. We will use this observation in this subsection to obtain geometric lower bounds on $ \Lambda_k(M,[g])$. We first prove Theorem \ref{theo.main'}:

\begin{proof}[Proof of Theorem \ref{theo.main'}]
We let $(M,g)$ be a closed Riemannian manifold of dimension $n\geq 3$. By the results in Hebey--Vaugon \cite{HebeyVaugon} there exists a positive constant $B_0$ such that, for every $u \in H^1(M)$, we have 
\begin{equation}  \label{SobAB:-1}
\left(\int_M |u|^{\frac{2n}{n-2}} dv_{g}\right)^{\frac{n-2}{n}} \leq K_{n}^2  \int_M u \Delta_g u dv_{g} + B_0 \int_M u^2 dv_{g},
\end{equation}
where $K_n$ is the optimal Sobolev constant given by \eqref{optimal:constant}. We will denote in the following 
$$B(M,g) = \inf \left\{ B_0 >0 \text{ such that } \eqref{SobAB:-1} \text{ is true with } B_0 \right\}. $$
It was proven in Hebey \cite[Proposition 5.1]{HebSob} that 
\begin{equation} \label{SobAB:-2}
 B(M,g) \ge \frac{n-2}{4(n-1)} K_n^2 \max_M \text{Scal}_g 
 \end{equation}
(where the latter inequality is obvious if $ \max_M \text{Scal}_g  \le 0$). By the resolution of the Yamabe problem (see Aubin \cite{AubinYamabe}, Trudinger \cite{Trudinger} and Schoen \cite{SchoenYamabe}), and up to replacing $g$ by a conformal metric, we may assume in the following that $g$ is a Yamabe metric and thus that $\text{Scal}_g$ is constant in $M$. 
By  \eqref{SobAB:-1} and since $P_g = \Delta_g + \frac{n-2}{4(n-1)} \text{Scal}_g$ we deduce that for every $u \in H^1(M)$ and every $\epsilon >0$ we have 
\begin{equation}  \label{SobAB:-3}
\left(\int_M |u|^{\frac{2n}{n-2}} dv_{g}\right)^{\frac{n-2}{n}} \leq K_{n}^2  \int_M u P_g u  dv_{g} + B_\epsilon \int_M u^2 dv_{g},
\end{equation}
where we have let $B_\epsilon = B(M,g) + \epsilon - \frac{n-2}{4(n-1)} K_n^2 \text{Scal}_g$. In particular it follows from  \eqref{SobAB:-2} that $B_\epsilon \ge \epsilon >0$. 
We may thus apply Theorem \ref{theo:main:bis} to $(M,g)$, with constants $A = K_n^2$ and $B_\epsilon$ and with $T \equiv \frac{n-2}{4(n-1)} \Scal_g$, which shows that for every $k \ge k_+$ we have
\begin{equation}  \label{lower_bound_n}
\Lambda_k(M,[g]) \geq  \Lambda_1(\mS^n) \left( e^{-1} k^{\frac{2}{n}} - (B(M,g)+\epsilon - \frac{n-2}{4(n-1)} K_n^2 \text{Scal}_g) \Vol(M,g)^{\frac{2}{n}} \right).
\end{equation}
Since we assumed that $g$ is a Yamabe metric we have $Y(M,[g]) =  \frac{n-2}{4(n-1)}\text{Scal}_g \Vol(M,g)^{\frac{2}{n}}$, where $Y(M,[g])$ is the Yamabe invariant given by \eqref{def:yamabe}. Letting $\epsilon \to 0$ in \eqref{lower_bound_n} thus gives 
\begin{equation}  \label{lower_bound_n_2}
\Lambda_k(M,[g]) \geq  \Lambda_1(\mS^n) \left( e^{-1} k^{\frac{2}{n}} - B(M,g) \Vol(M,g)^{\frac{2}{n}}\right) +  Y(M,[g]). 
\end{equation}
We may now define 
\begin{equation} \label{eq:BconfABprog} 
B(M,[g]) =  \inf B(M,g) \Vol(M,g)^{\frac{2}{n}}, \end{equation}
where the infimum is taken over all Yamabe metrics in $[g]$. Since the other quantities in \eqref{lower_bound_n_2} only depend on $[g]$, taking the infimum over Yamabe metrics in $[g]$ finally yields 
\begin{equation*}
\Lambda_k(M,[g]) \geq  \Lambda_1(\mS^n) \left( e^{-1} k^{\frac{2}{n}} - C(M,[g]) \right) 
\end{equation*}
with $C(M, [g]) = B(M,[g]) - \Lambda_1(\mS^n)^{-1} Y(M,[g])$, and proves Theorem \ref{theo.main'}. 
\end{proof}

Let us conclude this subsection by a remark. We introduced $\Lambda_k(P)$ in \eqref{def:Lambdak} for a general operator $P$ as a technical tool to prove Theorem \ref{theo:main:bis}. But we mention that investigating $\Lambda_k(P)$ for a non-geometric operator $P$ is of great interest in itself, as it provides a new and convenient variational problem whose extremals, when they exist, satisfy critical (systems of) equations canonically associated to $P$. This idea was recently applied in Cheikh Ali -- Premoselli \cite{CAP2} to obtain the first general existence theory for the non-coercive Br\'ezis-Nirenberg problem in dimension 3. \\

\subsection{On the number of non-positive eigenvalues for $P_g$}
\label{s=1section}
Our arguments in the previous subsections allow us to estimate the number of negative eigenvalues of $P_g$. This is the purpose of the next result:
 
\begin{theo} \label{s=1k+}
Let $(M,g)$ be a closed manifold such that $Y(M,[g]) <0$. Then $P_g$ has at most 
\begin{equation} \label{est:k:sharp}
 \left[   e^{\frac{n}{2}} \left(B(M,[g]) +  \Lambda_1(\mS^n) ^{-1} |Y(M,[g])| \right)^{\frac{n}{2}} \right]
 \end{equation}
non-positive eigenvalues, where $B(M,[g])$ is as in \eqref{eq:BconfABprog}. 
\end{theo} 

\begin{proof}
Under the assumption $Y(M,[g]) <0$ we have $k_+ \ge 2$ and $P_g$ has exactly $k_+-1 $ non-positive eigenvalues. Up to a conformal change we may again assume that $g$ is a Yamabe metric and that it satisfies \eqref{SobAB:-3}. With the latter we may thus apply Theorem \ref{theo:main:bis}, more precisely \eqref{est:kstar}, which states that 
$$k_+ -1 \le e^{\frac{n}{2}} \left( \epsilon + B(M,g) - \frac{n-2}{4(n-1)} K_n^2 \text{Scal}_g\right)^{\frac{n}{2}} \Vol(M,g) . $$ 
Since $g$ is a Yamabe metric and $Y(M,[g])< 0$ we have $- \frac{n-2}{4(n-1)} \text{Scal}_g  \Vol(M,g)^{\frac{2}{n}} = |Y(M,[g])|$. Since $k_+$ is a conformal invariant of $(M,[g])$ we may let $\epsilon \to 0$ and take the infimum over all Yamabe metrics in $[g]$: with \eqref{optimal:constant} and \eqref{eq:BconfABprog} we obtain that 
$$ k_+ -1 \le e^{\frac{n}{2}} \left(B(M,[g]) +  \Lambda_1(M,[g]) ^{-1} |Y(M,[g]) |\right)^{\frac{n}{2}} .$$
Taking the integer part concludes the proof. 
\end{proof}
It is a natural question, in view of Theorem \ref{s=1k+}, to wonder whether we can obtain an upper bound on $k_+$ solely in terms of the Yamabe invariant $Y(M,[g])$. The following result shows that the answer is always negative. We recall the definition of the (smooth) Yamabe invariant which is as follows: 
 $$ Y(M) = \sup_{g} Y(M,[g]), $$
 where the supremum is taken over all Riemannian metrics in $M$.
\begin{prop} \label{examplek+}
Let $M$ be a closed manifold of dimension $n\geq 3$. Let $c >\max(0, -Y(M))$ and $ \ell \in \mathbb{N} \backslash \{0\}$ be a fixed integer. There exists a Riemannian metric $g_{\ell,c}$ in $M$ such that $|Y(M,[g_{\ell,c}])| \leq c$ and $P_{g_{\ell,c}}$ has at least $\ell+1$ negative eigenvalues.
 \end{prop}
\begin{proof}
Let $\ell \ge 1$ and $c>\max(0, -Y(M))$ be fixed. We first claim that there exist $g$ a metric in $M$ and $h$ a metric in the sphere $\mS^n$ such that $Y(M,[g])<0, Y(\mS^n,[h]) <0$ and 
\begin{equation} \label{conditions:yamabe}
|Y(M,[g])|^{\frac{n}{2}} + \ell |Y(\mS^n,[h])|^{\frac{n}{2}} \leq 2^{\frac{n}{2}}c^{\frac{n}{2}}.
\end{equation}
Assume first that $Y(M) = 0$. Then by definition of $Y(M)$ as a supremum there exists a metric $g$ in $M$ with $- c  < Y(M,[g])<0$, i.e. $|Y(M,[g])| \le c$. Assume now that $Y(M) >0$. By a classical result of Aubin \cite{AubinScalaire} there exists a metric $g_0$ in $M$ satisfying $Y(M,[g_0])<0$, and by the definition of $Y(M)$ there exists another metric $g_1$ in $M$ satisfying $Y(M,[g_1]) >0$. Since $Y(M,[g])$ continuously depends on $g$ in the $C^2$ topology, a simple continuity argument shows that on any smooth path of metrics connecting $g_0$ to $g_1$ one can find a metric $g$ satisfying again $- c  < Y(M,[g])<0$, and hence $|Y(M,[g])| \le c$. Since $Y(\mS^n) >0$, the same argument applied to $\mS^n$ shows the existence of a metric $h$ in $\mS^n$ such that $| Y(\mS^n, [h]) |^{\frac{n}{2}} <(2^{\frac{n}{2}}-1) \frac{c^{\frac{n}{2}}}{l}$. Summing these estimates proves \eqref{conditions:yamabe}. 

Now, by the results of Trudinger \cite{Trudinger} the Yamabe invariants of $g$ and $h$ are attained:  there thus exist $u \in C^{\infty}(M)$ and $v \in C^{\infty} (\mS^n)$ such that 
\[
Y(M,[g]) \ =
\frac{\displaystyle \int_M u P_g u  dv_g}
{\left(\displaystyle \int_M |u|^\frac{2n}{n-2}  dv_g \right)^{\frac{n-2}{n}}} \quad \hbox{ and } \quad  
Y(\mS^n,[h]) = \frac{\displaystyle \int_{\mS^n} v P_h v  dv_h}
{\left(\displaystyle \int_{\mS^n} |v|^\frac{2n}{n-2} dv_h \right)^{\frac{n-2}{n}}}.
\]
Now choose points  $p \neq q \in \mS^n$ and $P \in M$ and let $\eta: \mR \to [0,1]$ be a smooth function  such that 
$\eta(x)= 0$ if $x \leq 1$ and $\eta(x)=1$ if $x \geq 2.$ Let $r_p, r_q, r_P$ denote respectively the distance functions $d_h(p,\cdot), d_h(q,\cdot)$ (defined in $\mS^n$)  and $d_g(P,\cdot)$ (defined in $M$).  
Let $\ep >0$ be small enough so that $B_h(p,\ep)$ and $B_h(q,\ep)$ are disjoint and define 
$$\begin{aligned} 
u_\ep & = \eta(r_P \ep^{-1}) \quad \text{ in } M, \\
v_\ep & = \eta(r_p \ep^{-1}) \eta(r_q \ep^{-1}) v \quad \text{ in } \mS^n \text{ and }\\
w_\ep & = \eta(r_p \ep^{-1}) v \quad \text{ in } \mS^n.\\
\end{aligned}  $$
In particular $u_\ep$ is supported in $M \backslash B_g(P, \ep)$, $v_\ep$ is supported in $\mS^n \setminus\left( B_h(p,\ep) \sqcup B_h(q,\ep) \right)$ and $w_\ep$ is supported in $\mS^n \setminus  B_h(p,\ep)$. By standard computations, 
$$\lim_{\ep \to 0} \int_{\mS^n} v_\ep P_h v_\ep  dv_h = \lim_{\ep \to 0} \int_{\mS^n} w_\ep P_h v_\ep  dv_h =  \int_{\mS^n} v P_h v  dv_h < 0, $$
and thus for $\ep$ small enough we have 
\begin{equation} \label{Pv<0}
\int_{\mS^n} v_\ep P_h v_\ep  dv_h <0  \quad \text{ and } \quad \int_{\mS^n} w_\ep P_h w_\ep  dv_h <0 .
\end{equation} 
In the same way if $\ep$ is small enough we have
\begin{equation} \label{Pu<0}
 \int_M u_\ep P_g u_\ep  dv_g <0.
\end{equation} 
We now  consider the connected sum 
$$M_{\ell}:=M \sharp S_1\sharp \cdots \sharp S_{\ell},$$ 
where each $S_i, 1 \le i \le \ell$ is a copy of $\mS^n$. In this connected sum the sphere $S_1$ is attached to $M$ via a handle that connects $B_g(P,\ep)$ in $M$ to $B_h(p, \ep)$ in $\mS^n$ and, for every $1 \le i \le \ell-1$, $S_i$ is attached to $S_{i+1}$ via a handle that connects $B_h(q, \ep)$ in $S_i$ to $B_h(p, \ep)$ in $S_{i+1}$. In this way $M \setminus B_g(P,\ep)$, $S_i \setminus \left( B_h(p,\ep) \sqcup B_h(q,\ep)\right)$ for $1 \le i \le \ell-1$ and $S_\ell \setminus B_h(p,\ep)$ naturally embed in $M_\ell$, and $M_\ell$ is diffeomorphic to $M$. By the results in Kobayashi \cite{Kobayashi} or Ammann--Dahl--Humbert \cite{AmmannDahlHumbert} there exists a metric $g_\ell = g_{\ep, \ell}$ in $M_\ell$ which equals $g$ in $M \setminus B_g(P,\ep)$ and equals $h$ in $S_i \setminus \left( B_h(p,\ep) \sqcup B_h(q,\ep)\right)$ for $1 \le i \le \ell-1$ and in $S_\ell \setminus B_h(p,\ep)$ and whose Yamabe invariant satisfies
$$ - \left( |Y(M,[g])|^{\frac{n}{2}} + \sum_{i=1}^{\ell} |Y(\mS^n,[h])|^{\frac{n}{2}}\right)^{\frac{2}{n}} \leq 2 Y(M,[g_\ell]) < 0. $$
Observe that the left-hand side is actually the Yamabe constant of the non-connected manifold 
$$(M,g) \sqcup (S_1,h) \sqcup \cdots \sqcup (S_\ell,h).$$
Using \eqref{conditions:yamabe} we now obtain that 
$$\left | Y(M,[g_\ell]) \right | \leq c. $$
For $1 \le i \le \ell-1$ we denote by $v_\ep^i$ the analogue of $v_\ep$ which is supported in $S_i \setminus\left( B_h(p,\ep) \sqcup B_h(q,\ep) \right)$ in $M_\ell$ and we denote by $v_\ep^\ell$ the analogue of $w_\ep$ which is supported in $S_\ell \setminus  B_h(p,\ep)$ in $M_\ell$. We let 
$$V:= \hbox{span} \left\{ u_\ep, v_\ep^1, \cdots, v_\ep^{\ell} \right\}.$$
The functions $u_\ep, v_\ep^1, \cdots, v_\ep^\ell$ have disjoint supports in $M_\ell$ and from \eqref{Pv<0} and \eqref{Pu<0} we get, for any $w \in V$, that
$$\int_{M_\ell} w P_{g_\ell} w dv_{g_\ell} < 0.$$
From \eqref{N=} we deduce that $P_{g_\ell}$ has at least $\ell$ non-positive eigenvalues. This proves Proposition \ref{examplek+}. 
\end{proof}

\section{Cwikel--Lieb--Rozenblum inequalities and eigenvalue-optimisation problems} \label{lieb-thirring}

Let $(M,g)$ be a closed Riemannian manifold of dimension $n \geq 3$. Let $P_0$ be a smooth self-adjoint linear differential operator having the form $P_0= \Delta_g +T$ where $T$ is a smooth function on $M$, and $V \in L^{\frac{n}{2}}(M)$ be fixed. We let $P=P_0 +V$. In this section we consider the problem of minimising weighted positive eigenvalues of $P$ over the set of positive weights. We establish a connection between this problem and inequalities of Cwikel--Lieb--Rozenblum (CLR) type for $P$. \\

For that purpose, we introduce notations. Let $\beta \in L^{\frac{n}{2}}(M)$, $\beta >0 $ a.e., and  $\mu_k(P, \beta)$ be as in \eqref{def:eigenvalues}. By Proposition \ref{prop:spectraltheorem}, $\mu_k(P, \beta) \to + \infty$ as $k \to + \infty$ and the corresponding eigenspaces have finite dimension, so that 
 $$\NN(P, \beta) := \sharp \Big \{ k \geq 1 \text{ s.t. }  \mu_k(P,\beta) < 0 \Big \},$$
is finite. Moreover, we directly deduce from the definition of $\mu_k(P,\beta)$, that $\NN(P, \beta)$ is independent of $\beta$ and that $\NN(P, \beta) = \NN(P)$, where we define
\begin{equation} \label{N=}
\NN(P):= \max \Big \{\dim (H), \,  H \in  \mathcal{G}_k(H^1(M)) \text{ and } \int_M u Pu dv_g < 0 \; \forall u \in H  \Big \}.
 \end{equation}
We also refer to the previous definition of $k_\star$ \eqref{def:kstar} and $\Lambda_k(P)$ for $k\geq k_\star$ \eqref{def:Lambdak}.
Notice that $k_* > \NN(P)$ by definition.

\subsection{Cwikel--Lieb--Rozenblum inequalities}

Assume in this subsection that $P$ is a coercive operator, that is that there exists $K >0$ such that
$$\left( \int_M |u|^{\frac{2n}{n-2}} dv_g \right)^{\frac{n-2}{n}} \leq K \int_M u P u dv_g \quad \text{ for every } u \in H^1(M).$$
In this case we have $k_* = 1$ by \eqref{def:eigenvalues}, where $k_*$ is as in \eqref{def:kstar}. We now relate $\Lambda_k(P)$ to the finite-rank {\em CLR constants} associated to $P$. They are defined as follows: for every $k \in \mathbb{N}^*$ we let
\begin{equation} \label{definition_Lk(P)}
L_k(P) = \sup_{\beta \in L^{\frac{n}{2}}(M) \backslash \{0\}, \beta \ge0} \frac{\min \big(k,\NN(P-\beta) \big)}{\int_M \beta^{\frac{n}{2}}dv_g }.
    \end{equation}
We also define 
\begin{equation} \label{definition_L(P)}
L(P) = \sup_{\beta \in L^{\frac{n}{2}}(M)\backslash \{0\}, \beta \ge0} \frac{\NN(P-\beta)}{\int_M \beta^{\frac{n}{2}}dv_g }.
    \end{equation}
Here, as in \eqref{N=} $\NN(P-\beta)$ denotes the number of negative eigenvalues of $P- \beta$. Note that the coercivity of $P$ is a necessary condition for $L(P)$ and $L_k(P)$ to be finite. 
Note also that $(L_k(P))_{k \ge 1}$ is non-increasing and that
\begin{equation} \label{L_kleqL}
L_k(P) \leq L(P) \quad  \hbox{ and }  \quad \lim_{k \to +\infty}  L_k(P) = L(P).
\end{equation}
We establish the following relation between $\Lambda_k(P)$ and $L_k(P)$:

\begin{prop} \label{gen_prop_FGL}
Let $k \ge 1$. Then 
$$ L_k(P) =  \max_{1 \le i \le k } \frac{i}{\Lambda_i(P)^{\frac{n}{2}}}.$$
\end{prop}
The right-hand side of the previous equality is finite since $\Lambda_{1}(P) >0$ by Lemma \ref{Lambdak:positif}. We prove Proposition \ref{gen_prop_FGL} in subsection \ref{FGLproof} below. Proposition \ref{gen_prop_FGL} is strongly inspired by similar results in the Euclidean case  that were recently obtained by Frank--Gontier--Lewin in \cite{FrankGontierLewin} and we which we now recall. Let $V \in L^{\frac{n}{2}}(\mR^n)$, $V \ge 0$ and consider $-\Delta +V$. It is well-known that this operator has a self-adjoint realization (see Reed--Simon \cites{ReedSimon75,ReedSimon78}) whose essential spectrum is non-negative and thus its negative eigenvalues, if they exist, are well-defined and isolated. The usual Cwikel--Lieb--Rozenblum (CLR) inequality \cites{Cwikel, Lieb1, Lieb2, Rozenblum1}   states that 
\begin{equation} \label{LTRn}
\NN(-\Delta + V) \leq L_n \int_{\mR^n} V^{\frac{n}{2}} dx,
\end{equation}
where $L_n < + \infty$ is by definition the optimal constant in this inequality (see also Lieb--Thirring  \cites{LiebThirring75,LiebThirring91} and Frank \cite{FrankLT} for a recent survey on these inequalities).  In \cite{FrankGontierLewin} the authors investigate a finite-rank version of this inequality as follows: 
$$L_n^{(k)} = \sup_{V \in L^{\frac{n}{2}}(\R^n) \backslash \{0\}, V \ge 0} \frac{\min \big( k, \NN(-\Delta + V) \big)}{\int_{\mR^n} V^{\frac{n}{2}} dx},$$
and they prove that
$$ L^{(k)} =  \max_{1 \le i \le k } \frac{i}{\Lambda_i^1(\mS^n)^{\frac{n}{2}}}$$
(see \cite[Section 3]{FrankGontierLewin}). Definition \eqref{definition_Lk(P)} is directly inspired from their work and Proposition \ref{gen_prop_FGL} in this paper is therefore a generalisation to closed manifolds of the results in \cite{FrankGontierLewin}. A crucial point in the analysis of \cite{FrankGontierLewin} is the so-called Birman--Schwinger principle \cite{ReedSimon78}, which states that the number of negative eigenvalues of $-\Delta -V$ is equal to the number of eigenvalues of the Birman--Schwinger operator $K_V = (-\Delta)^{- \frac12} V (-\Delta)^{- \frac12}$ which are strictly larger than $1$ (all counted with multiplicities). In subsection \ref{FGLproof}, we give an elementary proof of  Proposition \ref{gen_prop_FGL}  which does not use this principle. 
 The notion of \emph{weighted eigenvalues} that we introduce in \eqref{def:eigenvalues} is precisely a conformal analogue of the Birman--Schwinger principle and is the main ingredient in the proof of  Proposition \ref{gen_prop_FGL}.

\subsection{Proof of Proposition \ref{gen_prop_FGL}} \label{FGLproof} 

A first, simple observation is that $L_k(P)$ (and similarly $L(P)$) rewrites as 
\begin{equation*} 
L_k(P) = \sup_{\beta \in L^{\frac{n}{2}}(M) \backslash \{0\}, \beta > 0 \text{ a.e.}} \frac{\min \big(k,\NN(P-\beta) \big)}{\int_M \beta^{\frac{n}{2}}dv_g }.
    \end{equation*}
    Indeed, denote by $\tilde{L}_k(P)$ the right-hand side in the previous line. Then, obviously, $L_k(P) \ge \tilde{L}_k(P)$. If now $\beta \in L^{\frac{n}{2}}(M) \backslash \{0\}$ satisfies $\beta \ge 0$ a.e. we consider $\beta_\epsilon = \beta + \epsilon$ for $\epsilon >0$. Since $\beta_\epsilon > \beta$ we have $\NN(P- \beta_\epsilon) \ge \NN(P-\beta)$ and therefore $\min(k, \NN(P-\beta_\epsilon)) \ge \min(k, \NN(P-\beta))$. Thus, 
    $$ \tilde{L}_k(P) \ge \frac{\min(k, \NN(P-\beta_\epsilon))}{\int_M \beta_\epsilon^{\frac{n}{2}} dv_g} \ge \frac{\min(k, \NN(P-\beta))}{\int_M \beta_\epsilon^{\frac{n}{2}} dv_g}. $$  
    Letting $\epsilon \to 0$ yields $\tilde{L}_k(P) \ge \frac{\min(k, \NN(P-\beta))}{\int_M \beta^{\frac{n}{2}} dv_g}$ and taking the supremum over $\beta$ yields $\tilde{L}_k(P) \ge L_k(P)$. In the following we will thus always assume that the test-functions $\beta$ are positive a.e. in $M$.

\medskip

We first prove that 
\begin{equation} \label{eq:premiereetape}
 L_k(P) \ge  \max_{1 \le i \le k } \frac{i}{\Lambda_i(P)^{\frac{n}{2}}}. 
\end{equation}
Let $i \in \{ 1, \cdots, k \}$ be fixed. Observe that for all   $a>0$, 
$$ \mu_i(P,a \beta) \|a \beta\|_{L^{\frac{n}{2
}}} =  \mu_i(P, \beta) \| \beta\|_{L^{\frac{n}{2}}}.$$
Let $\ve >0$. By the definition \eqref{def:Lambdak} of $\Lambda_i(P)$, we may let $\beta >0$ such that 
$$\int_M \beta^{\frac{n}{2}} dv_g=1 \text{ and } \mu_i(P, \beta) \leq \Lambda_i(P) + \ve.$$ 
We let in the following
$$\beta'= (\Lambda_i(P) +3\ve ) \beta.$$
 Then by definition \eqref{definition_Lk(P)} of $L_k(P)$, we have
\begin{equation} \label{LkP1}
L_k(P) \geq \frac{\min(k, \NN(P- \beta'))}{ \int_M (\beta')^{\frac{n}{2}} dv_g}.
\end{equation}
By definition \eqref{def:eigenvalues} of $\mu_i(P, \beta)$, there is $V \in \mathcal{G}_i(H^1(M))$  such that for every $v \in V$, 
$$\mathcal{R}_{P, \beta}(v)  \leq  \mu_i(P,\beta) + \ve \leq \Lambda_i(P) + 2 \ve$$
which implies that, for every $v \in V$,
$$ \int_M vP v dv_g \leq (\Lambda_i(P) + 2 \ve) \int_M \beta v^2 dv_g.$$ 
Together with the definition of $\beta'$,  we deduce that all $v \in V \backslash \{0\}$,
$$\begin{aligned}
\int_M v (P- \beta')v  dv_g & = \int_M v P vdv_g  - (\Lambda_i(P) + 3 \ve) \int_M \beta v^2 dv_g \\
& \le - \ve \int_M \beta v^2 dv_g <0.
\end{aligned}$$
Using \eqref{N=} we then obtain that $\NN(P- \beta') \geq i$, and hence $\min(k, \NN(P-\beta') ) \ge i$. By definition of $\beta'$ we also have $\int_M (\beta')^{\frac{n}{2}} dv_g =(\Lambda_i(P) + 3\ep)^{\frac{n}{2}}$, and plugging the latter into (\ref{LkP1}) show that 
$$L_k(P) \geq    \frac{i}{\left(\Lambda_i(P) + 3\ve \right)^{\frac{n}{2}}}. $$
Letting $\ve \to 0$ proves \eqref{eq:premiereetape}.

We now prove that there exists $1 \le i \le k$ such that 
\begin{equation} \label{proof<}
L_k(P) \le  \frac{i}{\Lambda_i(P)^{\frac{n}{2}}}.
\end{equation}
Together with \eqref{eq:premiereetape} this will prove Proposition \ref{gen_prop_FGL}. Let $\ve>0$. From the definition \eqref{definition_Lk(P)} of $L_k(P)$, there exists 
$\beta_\ve \in L^{\frac{n}{2}}(M) \backslash \{0\}$, $\beta_\ve \ge 0$ such that 
$$\frac{\min(k,\NN(P-\beta_\ve))}{\int_M \beta_\ve^{\frac{n}{2}}dv_g } \geq L_k(P) - \ve.$$
It is obvious from its definition as a supremum that $L_k >0$, and hence, for $\ve$ small enough, $\min(k, \NN(P-\beta_\ve)) \in \{1,\cdots,k\}$. Up to passing to a subsequence as $\ve \to 0$, we may assume that 
 $i:=\min(k,\NN(P-\beta_\ve)) \in \{1,\cdots,k\} $ is constant. Along this subsequence, that we still denote by $\ve$, we then have 
 \begin{equation} \label{LkP3}
\|\beta_\ve\|_{L^{\frac{n}{2}}} \leq  \left(  \frac{i}{L_k(P) - \ve} \right)^{\frac{2}{n}}.
\end{equation}
By definition of $i$ and by \eqref{N=}, there exists an $i$-dimensional vector subspace $V \in \mathcal{G}_i(H^1(M))$ such that for all $v \in V$
$$\int_M vP v dv_g \leq  \int_M \beta_\ve v^2 dv_g \le \int_M \big( \beta_\ve + \ve \big) v^2 dv_g . $$
Since $ \beta_\ve + \ve >0$ a.e., the latter inequality shows, if we choose $V$ as a test-space in the definition \eqref{def:eigenvalues} of $\mu_i(P, \beta_\ve + \ve)$, that $\mu_i(P, \beta_\ve + \ve) \le 1$. Going back to the definition \eqref{def:Lambdak} of $\Lambda_i(P)$ we thus have 
$$\begin{aligned}
    \Lambda_i (P) & \leq \mu_i(P,\beta_\ve + \ve) \|\beta_\ve + \ve\|_{L^{\frac{n}{2}}}
    \leq  \|\beta_\ve + \ve\|_{L^{\frac{n}{2}}}.
\end{aligned}$$
Using \eqref{LkP3} and the triangle inequality then yields
$$  \Lambda_i (P)  - \ve \text{Vol}(M,g)^{\frac{2}{n}} \le  \left(  \frac{i}{L_k(P) - \ep} \right)^{\frac{2}{n}},$$
 and letting $\ve \to 0$ proves \eqref{proof<}. This concludes the proof of Proposition \ref{gen_prop_FGL}.

\section{Finite rank CLR constants and existence of extremal metrics for the conformal eigenvalues} \label{sec:optCLReigen}
In this section we investigate the relations between CLR-constants on manifolds and the existence of extremal metrics for $\Lambda_k(M,[g])$. In subsection  \ref{def_ext} we recall the definition of an extremal metric for $\Lambda_k(M,[g])$ and introduce a few notations. 
In subsection \ref{frCLR} we give several results which relate the behavior of CLR-constants to the existence of extremal metrics for $\Lambda_k(M,[g])$.  In subsection \ref{round_sph}, we reprove in particular that the finite rank CLR-constants are attained on the round sphere, which was already known by the work of Frank--Gontier-Lewin \cite{FrankGontierLewin}. In subsection  \ref{proof:theo:super} we prove Theorem \ref{theo:super} and finally in 
subsection \ref{new_ex} we provide new explicit examples of manifolds $(M,g)$ where $\Lambda_k(M,[g])$ admits extremal metrics.

\subsection{Extremal metrics for $\La_k(M,[g])$} \label{def_ext}
It has been known since the work of Ammann--Humbert \cite{AmmannHumbert} and Gursky--Perez Ayala \cite{GurskyPerez} that extremal metrics for $\Lambda_k(M,[g])$, if they exist, may not be smooth. In general they belong to the class of \emph{generalised metrics} of the form $h=\beta g$, where $\beta \in L^{\frac{n}{2}}(M) \backslash \{0 \}, \beta \ge 0$ a.e., and investigating them first requires to extend the definition \eqref{def:eigenvalues} of weighted eigenvalues $\mu_k(P,\beta)$ to nonnegative weights $\beta$ that may vanish on a set of positive measure. We have investigated this question in detail in \cite{HumbertPetridesPremoselli} where we have shown in particular (see Theorem 1.2 and Remark 4.3 in \cite{HumbertPetridesPremoselli}) that extremal metrics for $\La_k(M,[g])$, if they exist, are of the form 
$h = \beta g$ for some function $\beta \in L^{\frac{n}{2}}(M)$, $\beta >0$ a.e. in $M$. In the following we will thus identify extremal metric for $\Lambda_k(M,[g])$ with a weight $\beta \in L^{\frac{n}{2}}(M), \beta >0$ a.e in $M$, which realises the minimum in the equality \eqref{egalite:invariants}.

 We recall that $g_0$ denotes the round metric in $\mathbb{S}^n$. Let $(M,g)$ be a closed manifold of dimension $n$. In this whole section, in order to make computations easier to read, we will let, for $k \ge 1$,
\begin{equation} \label{def:akbk} 
a_k := \La_{k + k_+-1}(M,[g])^{\frac{n}{2}} \; \hbox{ and }\; b_k := \La_k(\mathbb{S}^n)^{\frac{n}{2}}, 
\end{equation}
and we define $a_0 = b_0 = 0$. Using these notations we first rephrase the main existence result in \cite{HumbertPetridesPremoselli} that we will extensively use in this section:
\begin{theo}[{\cite[Theorem 6.2 and Proposition 6.3]{HumbertPetridesPremoselli}}] \label{theo:mainHPP1}~\\
\textbf{Case of the round sphere:} for every $k \geq 1$ we have
\begin{equation} \label{bk}
b_k \leq \min_{1 \leq j \leq k-1 } (b_j + b_{k-j}).
\end{equation}
In addition,
\begin{itemize} 
\item If this inequality is strict, then $b_k$ is attained
\item If $b_k$ is not attained, there is $1 \leq j \leq k$ such that $b_k = b_j + b_{k-j}$ and $b_j$ is attained.
\end{itemize} ~\\
\textbf{Case of a closed manifold $(M,g)$:} for every $k \ge 1$ we have 
\begin{equation} \label{ak}
a_k \leq \min_{0 \leq j \leq  k-1 } (a_j + b_{k-j}) .
\end{equation}
In addition,
\begin{itemize} 
\item If this inequality is strict, then $a_k$ is attained.
\item If $a_k$ is not attained then either $a_k = b_k$ or there is $1 \leq j \leq k$ such that $a_k = a_j + b_{k-j}$ and $a_j$ is attained.
\end{itemize}
\end{theo}

\subsection{Finite rank CLR constants on coercive Yamabe operators} \label{frCLR}
In this subsection we assume that $(M,g)$ is of positive Yamabe type, that is its conformal laplacian $P_g$ is coercive. We have that $\Lambda_k(P_g) = \Lambda_k(M,[g])$ by \eqref{egalite:invariants}. Using \eqref{definition_Lk(P)} and \eqref{definition_L(P)} we define, for $k \ge 1$, 
\begin{equation} \label{defL_kMg} L_k(M,[g]) = L_k(P_g) \quad \text{ and } \quad  L_\infty(M,[g]) = L(P_g) \end{equation} 
which we call the (finite and ininite rank) CLR constants for $P_g$ on $(M,g)$. By Proposition \ref{gen_prop_FGL} and \eqref{egalite:invariants}, we obtain that 
\begin{equation} \label{eq:propPgsL} 
L_k(M,[g])^{-1} = \min_{1\leq j \leq k} \frac{\Lambda_j(M,[g])^{\frac{n}{2}}}{j} \text{ and } L_\infty(M,[g])^{-1} = \inf_{j\geq 1} \frac{\Lambda_j(M,[g])^{\frac{n}{2}}}{j},
\end{equation}
which with \eqref{def:akbk} rewrites as 
\begin{equation} \label{eq:propPgsLab} 
L_k(M,[g])^{-1} = \min_{1\leq j \leq k} \frac{a_j}{j} \quad \text{ and } \quad L_k(\mS^n)^{-1} = \min_{1\leq j \leq k} \frac{b_j}{j}. 
\end{equation}
Recalling the definition of $\Lambda_\infty(M,[g])$ in \eqref{Lambdaleq}, from \eqref{eq:propPgsL} we obtain that 
\begin{equation} \label{eq:CLRinfiniteeigen} \Lambda_\infty(M,[g])^{\frac{n}{2}} \geq L_\infty(M,[g])^{-1}. \end{equation}
Thus $\Lambda_\infty(M,[g])$ in Theorem \ref{theo:main} is related to the optimal constant for the Riemannian CLR inequality \eqref{definition_L(P)}. In the special case of the round sphere $(\mS^n, g_0)$, we denote $L_k(\mS^n)=L_k(\mS^n,[g_0])$ and we have by Fekete's lemma \eqref{fekete}
\begin{equation} \label{eq:CLRinfiniteeigensphere} \Lambda_\infty(\mS^n)^{\frac{n}{2}} = L_\infty(\mS^n)^{-1}.  \end{equation}
 We have, since $(\mS^n \backslash \{pt\},g_0)$ is conformally equivalent to $\R^n$ by the stereographic projection, 
\begin{equation} \label{LTRn:2}  \Lambda_\infty(\mS^n)^{\frac{n}{2}} = L_\infty(\mS^n)^{-1} = L_n^{-1},
\end{equation}
where $L_n$ is the optimal CLR constant in $\R^n$ given by \eqref{LTRn} and
\begin{equation} \label{LTRn:2'} L_k(\mathbb{S}^n) = L_n^{(k)},
\end{equation}
where $L_n^{(k)}$ for $k\geq 1$ are the optimal finite rank CLR constant in $\R^n$ defined shortly after \eqref{LTRn}. The optimal value of $L_n$ is still unknown and we refer to Frank \cite{FrankLT} for a review of the results available on $\Lambda_\infty(\mS^n)$. From \eqref{upperlim} and \eqref{eq:propPgsL}, we immediately obtain the following result: 

\begin{prop} \label{comparCLR}
Let $(M,g)$ be a closed Riemannian manifold of dimension $n \ge 3$. Assume that $P_g$ is coercive. Then 
$$L_k(M,[g]) \geq L_{k}(\mathbb{S}^n) \quad \text{ for every } k \geq 1,  \text{ and } L_\infty(M,[g]) \geq L_{\infty}(\mathbb{S}^n). $$
\end{prop}

A natural question is whether $L_k(M,[g])$ is attained or not, i.e. if there exists a non-zero function $\beta \in L^{\frac{n}{2}}(M) \backslash \{0\}$, $\beta \geq 0$ a.e.,  such that 
$$L_k(M,[g]) = \frac{\min(k, \NN (P_g - \beta)) }{ \int_M \beta^{\frac{n}{2}} dv_g }.$$
We know this to hold true when $(M,[g])$ is conformally diffeomorphic to the standard sphere, as proven in \cite[Corollary 12]{FrankGontierLewin}. In the following proposition, we prove a slight generalisation of their result (see Corollary \ref{cor_L_attained} below)
\begin{prop} \label{lem_L_attained}
Let $(M,g)$ be a closed Riemannian manifold of dimension $n \ge 3$ such that $P_g$ is coercive. We assume that for some $k \geq 2$, $L_{k}(M,[g]) > L_{k-1}(M,[g])$, and that one the following conditions holds
\begin{itemize}
\item $(M,[g])$ is conformally diffeomorphic to $(\mS^n,[g_0])$ or
\item $L_{k}(\mS^n) = L_{k-1}(\mS^n)$ or
\item $L_k(M,[g]) > L_{k}(\mS^n)$
\end{itemize}
Then $\Lambda_k(M,[g])$ is attained.
\end{prop}

\begin{proof}
Since $P_g$ is coercive we have $k_+ = 1$. Let $k\geq 2$ be such that $L_{k}(M,[g]) > L_{k-1}(M,[g])$. From \eqref{eq:propPgsLab}
we have for all $1 \leq j \leq k-1$
\begin{equation} \label{eq}
\frac{a_j}{j}  >\frac{a_k}{k}.
\end{equation}
In particular, using \eqref{eq} yields for any $1 \leq j\leq k-1$
\[ a_k = \frac{j}{k} a_k + \frac{k-j}{k} a_{k} <  a_j + a_{k-j}.
\]
Since $a_j \le b_j$ by \eqref{upperlim} we obtain 
\begin{equation} \label{eq2} a_k  < \min_{1\leq j \leq k} \left( a_j + b_{k-j} \right).
\end{equation}
If  $(M,[g])$ is conformally diffeomorphic to $(\mS^n,[g_0])$ a direct application of Theorem \ref{theo:mainHPP1} implies that $\Lambda_k(M,[g]) = \Lambda_k(\mS^n)$ is attained, which proves Proposition \ref{lem_L_attained} in this case. \\

We may thus assume from now on that $(M,[g]) \neq (\mS^n,[g_0])$. We proceed by contradiction and assume that  $\Lambda_k(M,[g])$ is not attained. Theorem \ref{theo:mainHPP1} then shows that there exists  $0 \leq j \leq k-1$ such that :
\[a_k = a_j + b_{k-j}.\]
From \eqref{eq2}, we obtain that $j=0$  which implies that 
\begin{equation} \label{eq:intermediaire}
 \Lambda_{k}(\mathbb{S}^n) = b_k = a_k = \Lambda_{k}(M,[g]).
 \end{equation} 
 Since we originally assumed that $L_{k}(M,[g]) > L_{k-1}(M,[g])$, \eqref{eq:intermediaire} shows with \eqref{eq:propPgsLab} that $L_k(M,[g])^{-1} = \frac{a_k}{k} = \frac{b_k}{k}  \ge L_k(\mS^n)^{-1}$, and hence that $L_k(\mS^n) \geq L_k(M, [g])$. Thus, by Proposition \ref{comparCLR},  $L_k(\mS^n) = L_k(M, [g])$. If $L_k(M,[g]) > L_{k}(\mS^n)$ this gives a contradiction. \\

To prove Proposition \ref{lem_L_attained}, it thus remains to prove that if $L_k(M,[g]) = L_{k}(\mS^n)$ then $L_{k}(\mS^n) > L_{k-1}(\mS^n)$ holds true. This will prove by contrapositive that in this case,  $L_{k}(\mS^n) =  L_{k-1}(\mS^n)$ implies that $\Lambda_k(M,[g])$ is  attained. For this, we again observe that from $\eqref{upperlim}$ we have $b_j \geq a_j$ for every $j \ge 1$ and thus, using \eqref{eq} and \eqref{eq:intermediaire}, we deduce that for all $1 \leq j<k$ we have
\begin{equation} \label{e3}
\frac{b_j}{j}  >\frac{b_k}{k}.
\end{equation}
From \eqref{eq:propPgsLab}, this implies that $L_k(\mS^n) > L_{k-1}(\mS^n)$ and completes the proof of Proposition \eqref{lem_L_attained}.
\end{proof}

The following corollary was already proven in  \cite[Corollary 12]{FrankGontierLewin}. We reprove it using our notations:
\begin{corol} \label{cor_L_attained}
$L_k(\mS^n)$ is attained for any $k\geq 1$. Moreover, $L_\infty(\mS^n)$ is attained if and only if the sequence $\left( L_k(\mS^n) \right)_{k\geq 1} $ is eventually constant.
\end{corol}

\begin{proof}
Let $k \geq 1$. From \eqref{eq:propPgsLab}, there exists  $i$, $1 \leq i \leq k$ such that  
$$L_k(\mS^n)= \frac{i}{b_i}.$$
Without loss of generality, $i$ can be chosen minimal. Then, it suffices to prove that $\Lambda_i(\mathbb{S}^n)$ is attained.  If $i=1$ then this is true since $\Lambda_1(\mS^n)$ is attained by the round metric by \eqref{optimal:constant}.  If $i \geq 2$, by \eqref{eq:propPgsL} and the fact that $i$ is minimal, we have  
$$L_k(\mS^n)= L_i(\mS^n)>L_{i-1}(\mS^n).$$
From Proposition \ref{lem_L_attained},  $\Lambda_i(\mathbb{S}^n)$ (and hence $L_k(\mathbb{S}^n)$) is attained. If now $\left(L_k(\mS^n)\right)_{k\geq k'}$ is constant for some $k'$ then $L_\infty(\mS^n)$ is attained. Conversely, if $L_\infty(\mS^n)$ is attained then this means that there exists $\beta \in L^{\frac{n}{2}}(M) \backslash \{0\}$, $\beta \geq 0$, such that 
$$\frac{\mathcal{N}(P_{g_0}-\beta)}{\int_M \beta^{\frac{n}{2}} dv_g }=L_\infty(\mS^n).$$
Set $k_0 = \mathcal{N}(P_{g_0}-\beta)$. Then, by definition of $L_{k_0}(\mS^n)$, 
$$ L_\infty(\mS^n) \geq L_{k_0}(\mS^n)  \geq \frac{\min(k_0,\mathcal{N}(P_{g_0}-\beta))}{\int_M \beta^{\frac{n}{2}} dv_g} =L_\infty(\mS^n).$$
Since $(L_k(\mS^n))_{k \ge k_0}$ is non-decreasing this implies that $\left( L_k(\mS^n) \right)_{k\geq k_0}$ is constant.
\end{proof}

\subsection{The case of the round sphere} \label{round_sph}
As we mentioned in the introduction the value of $\Lambda_\infty(\mS^n)$ is still unknown. 
It  coincides with the optimal constant in the CLR inequality in $\R^n$ by \eqref{LTRn:2}. The following reformulates a conjecture of Glaser--Grosse--Martin \cite{GGM78}, which also appears in Frank \cite{Frank}:
\begin{conj}[\cite{GGM78}] \label{conjectureGGM}
There exists $i_0  \geq 1$ such that \begin{equation}
\label{conj_eq}
\Lambda_\infty(\mS^n)= \min_{i \geq 1}  \frac{\Lambda_i(\mS^n)}{i^{\frac{2}{n}}} = \frac{\Lambda_{i_0}(\mS^n)}{i_0^{\frac{2}{n}}}.
\end{equation}
In addition, if $n \leq 6$, then this holds true with $i_0=1$ and the sequence $\left( L_k(\mS^n) \right)_{k\geq 1} $ is constant. 
\end{conj}
Note that in this conjecture, $i_0=1$ can be true only if $n \leq 6$. This is a consequence of the following result   which is implicitly contained in \cite[Theorem 1.7]{HumbertPetridesPremoselli}  and was proven by different techniques in \cite[Theorem 10]{FrankGontierLewin}: 
\begin{prop}
We assume that $n \ge 7$. Then $\Lambda_\infty(\mS^n) <\Lambda_1(\mS^n)$.
\end{prop}
\begin{proof}
$\Lambda_1(\mS^n)$ is always attained by \eqref{optimal:constant} and we proved in \cite[Theorem 1.6]{HumbertPetridesPremoselli} that $\Lambda_2(\mS^n)$ is never attained. Now, if $n \ge 7$, we proved in \cite[Theorem 1.7]{HumbertPetridesPremoselli} that the least integer $k \in \{3, \cdots, n+1\}$ for which $\Lambda_k(\mS^n)$ is attained satisfies $\Lambda_k(\mS^n)^{\frac{2}{n}} < k\Lambda_1(\mS^n)^{\frac{2}{n}}$, which proves the result by \eqref{fekete}. 
\end{proof}

\begin{rem}
The first two eigenvalues of the conformal Laplacian on the round sphere $(\mS^n,g_0)$ of radius $1$ and volume $\omega_n$ are given by
\[ \lambda_1(g_0) = \frac{n(n-2)}{4} \text{ and } \lambda_k(g_0) = \frac{n(n+2)}{4} \text{ for } 2 \leq k \leq n+2. \]
As a consequence,
\begin{equation} \label{eq:roundspheren+2} b_{n+2}^{\frac{2}{n}} = \Lambda_{n+2}(\mS^n) \leq \lambda_{n+2}(g_0)\omega_n^{\frac{2}{n}}  = \frac{n(n+2)}{4} \omega_n^{\frac{2}{n}}  \end{equation}
and 
\[ b_1^{\frac{2}{n}} = \Lambda_{1}(\mS^n) = \lambda_1(g_0)\omega_n^{\frac{2}{n}}  = \frac{n(n-2)}{4} \omega_n^{\frac{2}{n}}.  \]
Assume that $n=6$ and Conjecture \ref{conjectureGGM} is true. Then  $L_8(\mS^6) = L_1(\mS^6)$ and the previous computations and \eqref{eq:propPgsLab} would yield
\[ 6^3 \omega_6 = b_1 \leq \frac{b_8}{8} \leq 6^3 \omega_6 . \]
Thus the inequality in \eqref{eq:roundspheren+2} would becomes an equality and the round sphere would minimise $\Lambda_{8}(\mS^6)$. This would provide an example of a manifold $(M,g)$ and an integer $k \ge 1$ where $\Lambda_k(M,[g])$ is attained while the assumptions of Proposition \ref{lem_L_attained} are not satisfied, since $(L_k(\mS^n))_{k \ge 1}$ would be constant.
\end{rem}

\subsection{Proof of Theorem \ref{theo:super}} \label{proof:theo:super}

We are now in position to prove Theorem \ref{theo:super}. Its proof \ref{theo:super} uses the rigidity results of Theorem \ref{theo:mainHPP1}: in particular it uses that non existence of an extremal metric for $\Lambda_k(M,[g])$ implies the equality case in \eqref{subadditive} or in \eqref{upperlim}.

\begin{proof}[Proof of Theorem \ref{theo:super}]
 The proof proceeds by contradiction: we assume that there exists $k_0 \ge 1$ such that no conformal eigenvalue $a_k = \Lambda_{k+k_+-1}(M,[g])$ is attained when $k \ge k_0$. For any $k \ge k_0$ we may thus apply Theorem \ref{theo:mainHPP1}
to $a_k$, which states that the following dichotomy holds: 
\begin{itemize}
\item Either $a_k = b_k$, or 
\item There exists $j \in \{ 1, \dots, k-1\} $ such that $a_j = \Lambda_{j+k_+-1}(M,[g])$ is attained and $ a_k = a_j + b_{k-j} $.
\end{itemize}
Fix $k \ge k_0$. If the first alternative holds true at $k$ we have $a_k = b_k \ge b_{k-k_0+1}$ since the sequence $(b_k\big)_{\{ k \ge 1\}}$ is increasing. If the second alternative holds true at $k$, and since $a_j$ is attained, then we have by assumption $j \le k_0-1$ and hence $k-j \ge k-k_0 + 1$. Thus we obtain in any case that
$$ a_k \ge b_{k-k_0+1}.$$
Dividing by $k$ and using \eqref{fekete} gives:
$$\begin{aligned} 
 k^{-1} a_k &  \ge \left( \frac{k-k_0+1}{k}\right) \frac{b_{k-k_0+1}}{k-k_0+1  } \ge \left( \frac{k-k_0+1}{k}\right)  \Lambda_{\infty}(\mS^n)^{\frac{n}{2}} , 
 \end{aligned} $$
and taking the $\liminf$ as $k \to + \infty$ gives $ \Lambda_\infty(M,[g]) \ge \Lambda_\infty(\mS^n)$. This contradicts \eqref{gap:infini} and concludes the proof. 
\end{proof}

Theorem \ref{theo:super} is closely related to Conjecture \ref{conjectureGGM} as we now explain. First, the following immediate corollary of Proposition \ref{lem_L_attained} and Theorem \ref{theo:super} sheds some light on the possible implications of the validity of Conjecture \ref{conjectureGGM} on any closed manifold:
\begin{corol} \label{cor_L_attained2}
Let $(M,g)$ be a closed Riemannian manifold of dimension $n \ge 3$. Assume that $P_g$ is coercive. We assume that $\left( L_k(\mS^n)\right)_{k\geq 1}$ is eventually constant (i.e., we assume that Conjecture \ref{conjectureGGM} holds true in dimension $n$). Then 
\begin{itemize}
\item either $\Lambda_k(M,[g])$ is attained for infinitely many $k$.
\item or $\left( L_k(M,[g])\right)_{k\geq 1}$ is eventually constant and $\Lambda_\infty(M,[g]) = \Lambda_\infty(\mS^n)$.
\end{itemize}
\end{corol}
On a closed manifold $(M,g)$ which is not conformally diffeomorphic to the round sphere, therefore the single condition $\Lambda_\infty(M,[g]) < \Lambda_\infty(\mS^n)$ on the density at infinity leads to the existence of extremals for infinitely many conformal eigenvalues. So far we are not able to produce explicit examples for which the gap assumption \eqref{gap:infini} is true, but Corollary \ref{cor_L_attained2} provides a strong motivation to find examples. In the case of the round sphere $(\mS^n,g_0)$, in particular, Corollary \ref{cor_L_attained2} shows that if only finitely many invariants $\Lambda_k(\mS^n)$, $k \ge 1$, admit extremal metrics, Conjecture \ref{conjectureGGM} is true. 
On the contrary, of course, if Conjecture \ref{conjectureGGM} is false, this means that there is an infinite set of integers $k \geq 1$ such that  
\begin{equation}  \label{min>min} 
L_k(\mS^n)^{-1} = \min_{1 \leq i \leq k} \frac{\Lambda_i(\mS^n)^{\frac{n}{2}}}{i} > 
 \min_{1 \leq i \leq k+1} \frac{\Lambda_i(\mS^n)^{\frac{n}{2}}}{i} = L_{k+1}(\mS^n)^{-1}.
 \end{equation}
Proposition \ref{lem_L_attained} would then imply that for any such integer $k$,  $\Lambda_k(\mS^n)$ admits an extremal metric, and would thus show that infinitely many invariants $\Lambda_k(\mS^n)$ are attained.

\subsection{New examples of attained conformal eigenvalues} \label{new_ex}

In \cite[Theorem 1.7]{HumbertPetridesPremoselli}, we proved that when $n \geq 7$ there exists a minimal integer $k_n \in \{3, \cdots, n+1\}$ such that $b_{k_n} = \Lambda_{k_n}(\mS^n)$ is attained. We showed that $k_n$ satisfies $\Lambda_{k_n}(\mS^n)  < k_n^{\frac{2}{n}} \Lambda_1(\mS^n)$, or equivalently $b_{k_n}  < k_n^{\frac{2}{n}} b_1$ which implies by \eqref{eq:propPgsLab} that 
$L_{k_n}(\mS^n) > L_1(\mS^n)$. In particular, $k_n$ is the minimal integer $k$ larger or equal than $2$ for which $L_{k}(\mS^n) > L_{k-1}(\mS^n)$. Let now $(M,g)$ be a closed manifold of dimension $n$ such that $P_g$ is coercive. When $n \geq 11$ and $g$ is not locally conformally flat, we were able to prove in  \cite[Theorem 1.11]{HumbertPetridesPremoselli} that $\Lambda_k(M,[g])$ is attained for every $k \leq k_n-1$. Under these assumptions, the question of whether $\Lambda_{k_n}(M,[g])$ is attained remains open. The following result extends \cite[Theorem 1.11]{HumbertPetridesPremoselli} and proves the latter under an additional assumption. It applies to many explicit examples:

\begin{theo} \label{k<kn} 
Assume that $n \ge 11$ and that $(M,g)$ is not locally conformally flat. There exists a constant $\al_n>0$ depending only on $n$ such that if $\Lambda_1(M,[g]) \leq \al_n$ then $\Lambda_{k_n}(M,[g])$ is attained.
\end{theo}

Under the assumptions of Theorem \ref{k<kn}, for every $1 \le \ell \le k_n$, $\Lambda_{\ell}(M,[g])$ is attained. In particular,  $\Lambda_3(M,[g])$ is attained.

\medskip

Before proving Theorem \ref{k<kn}, we recall the following lemma, which is proven in \cite[Proposition 9.1]{HumbertPetridesPremoselli} by test-function arguments:
\begin{lemme} \label{test-funct}
Under the assumptions of Theorem \ref{k<kn}, assume in addition that $\Lambda_k(M,[g])$ is attained. Then 
$$a_{k+1} <a_k +b_1.$$
\end{lemme}

\begin{proof}[Proof of Theorem \ref{k<kn}] We first notice, by definition of $k_n$, that for all $i<k_n$, $L_i(\mS^n) = L_1(\mS^n)= \frac{1}{b_1}$ and by \eqref{eq:propPgsLab} we then have $b_i \geq  i b_1.$ But by \eqref{ak} and a recursive argument we also obtain that $b_i \leq i b_1$. Hence  for $i \le k_n-1$ we have 
\begin{equation} \label{bi=ib1}
b_i=ib_1.
\end{equation}
Let now 
 $$  \al_n:= (\La_{k_n}(\mathbb{S}^n)^{\frac{n}{2}} - \La_{k_n-1}(\mathbb{S}^n)^{\frac{n}{2}})^{\frac{2}{n}}$$
 and assume that $\La_1(M,[g]) \leq \al_n$. Note that by \cite[Theorem 1.10]{HumbertPetridesPremoselli}, $\al_n>0$. Using \eqref{def:akbk} this equation reads as 
 \begin{equation} \label{assumThm1.11}
a_1 \leq b_{k_n}-b_{k_n-1}.
\end{equation}
 As explained in the discussion above $\Lambda_k(M,[g])$ is attained for $k < k_n$. From Lemma \ref{test-funct} we then get that 
\begin{equation} \label{ak+b1}
a_{k_n} < a_{k_n-1}+b_1.
\end{equation}
We claim that 
 \begin{equation} \label{mink*}
  a_{k_n-1}+b_1= \min_{0 \leq j \leq k_n-1} \left(a_j +b_{k_n -  j }\right).
\end{equation}
Indeed, let $j \leq k_n-1$. Assume first that 
$j \geq 1$. Then, by (\ref{ak}) and (\ref{bi=ib1}) we have 
$$\begin{aligned}
a_{k_n-1} & \leq a_j + b_{k_n-j}  = a_j +(k_n-j-1) b_1 \end{aligned}$$
 We deduce again from (\ref{bi=ib1}),  since $k_n-j <k_n$, that 
$$\begin{aligned}
 a_{k_n-1}+b_1& \leq a_j+(k_n-j)b_1  =  a_j +b_{k_n -j}.\end{aligned}$$
 Setting $j=1$ in the last line we now get 
$$ a_{k_n-1}+b_1\leq a_1 + b_{k_n-1}.$$ 
Using \eqref{assumThm1.11}, this becomes 
 $$ a_{k_n-1}+b_1 \leq b_{k_n}= a_0+b_{k_n -0}.$$ 
This proves \eqref{mink*}. With \eqref{mink*}, \eqref{ak+b1} shows that the strict inequality in \eqref{ak} is satisfied, which implies 
 that $\La_{k_n}(M,[g])$ is attained and concludes the proof. 
\end{proof}

\appendix

\section{Positivity of $\Lambda_k(P)$} \label{Lambdak:pos}

In this short section we let again $P_0=\Delta_g +T$ where $T$ is a smooth function in $M$. We  let  $V \in L^{\frac{n}{2}}(M)$ and $P=P_0 +V$. We let $k_*$ be defined as in \eqref{def:kstar} and $\Lambda_{k_*}(P)$ be as in \eqref{def:Lambdak}. 

\begin{lemme} \label{Lambdak:positif}
We have $\Lambda_{k_*}(P) > 0$. 
\end{lemme}

Since $(\Lambda_k(P))_{k \ge k_*}$ is non-decreasing we then have $\Lambda_k(P) >0$ for every $k \ge k_*$. When $P =P_g$, and by \eqref{egalite:invariants}, Lemma \ref{Lambdak:positif} shows that $\Lambda_{k_+}(M,[g]) = \Lambda_{k*}(P_g) >0$.

\begin{proof}
We adapt the arguments from \cite[Lemma 2.2]{HumbertPetridesPremoselli}. That $\Lambda_{k_*}(P) \ge 0$ follows from its definition. We now let $\beta$, with $\Vert \beta \Vert_{L^{\frac{n}{2}}} = 1$ and $\beta >0$ a.e. By Proposition \ref{prop:spectraltheorem} there exists $\vp$ a generalised eigenfunction satisfying $\int_M \beta \vp^2 dv_g = 1$ and 
\begin{equation} \label{eq:vecteursvpi} 
P \vp = \mu  \beta \vp \quad \text{ in } M, 
\end{equation}
where we have let $\mu = \mu_{k_*}(P, \beta)$. Since the sign of $\mu_{k_*}(P, \beta)$ does not depend on $\beta$, it follows from \eqref{def:kstar} that $ \mu >0$.  Now, we decompose $\vp$ as 
 $$ \vp = k + w $$
where $k \in \ker(P)$ and $w \in \ker(P)^{\perp}$, where the orthogonal is taken with respect to the standard $H^1(M)$-scalar product. It follows from standard elliptic theory that there exists $C_e >0$, depending only on $P$ such that, for any $u \in \ker(P)^{\perp}$, 
\begin{equation} \label{eq:inv:noyau}
 \Vert u \Vert_{H^1} \le C_e \Vert P u \Vert_{H^{-1}},
 \end{equation}
 where $H^{-1}(M)$ denotes the dual space of $(H^1(M), \Vert \cdot \Vert_{H^1})$ and $\Vert \cdot \Vert_{H^{-1}}$ is the dual norm. Since $k \in \ker(P)$, $w \in \ker(P)^{\perp}$ satisfies 
\begin{equation} \label{eq:wi}
 P w = \mu \beta \vp \quad \text{ in } M 
 \end{equation}
so that by \eqref{eq:inv:noyau} we have 
 \begin{equation} \label{eq:dual}
 \Vert w \Vert_{H^1} \le C_e \mu \Vert  \beta \vp \Vert_{H^{-1}}.
 \end{equation} 
 Since $\beta \in L^{\frac{n}{2}}(M)$, Sobolev's inequality  shows that $\mu \beta \vp \in L^{\frac{2n}{n+2}}(M) \subset H^{-1}(M)$ and that $  \Vert \beta \vp \Vert_{H^{-1}} \le C \Vert \beta \vp \Vert_{L^{\frac{2n}{n+2}}}$, where $C$ is the optimal constant in Sobolev's inequality $\Vert w \Vert_{L^{\frac{2n}{n-2}}} \le C \Vert w \Vert_{H^1}$ for $w \in H^1(M)$, and it depends only on $n,M,g$. H\"older's inequality then shows that,
 \begin{equation*}
   \Vert \beta \vp \Vert_{L^{\frac{2n}{n+2}}}^{\frac{2n}{n+2}}   \le \left( \int_M \beta^{\frac{n}{2}}dv_g \right)^{\frac{2}{n+2}} \left( \int_M \beta \vp^2 dv_g \right)^{\frac{n}{n+2}} = 1.
   \end{equation*} 
Therefore, \eqref{eq:dual} becomes
 \begin{equation} \label{eq:dual2}
 \mu \ge (C C_e)^{-1} \Vert w \Vert_{H^1} .
 \end{equation} 
Now, we look for a lower bound for $\Vert w \Vert_{H^1}$. We first integrate \eqref{eq:vecteursvpi} against $k$. Since $k \in \ker (P) $ and $P$ is self-adjoint we have 
\begin{equation*}
 0 = \int_M (P k) \vp dv_g = \int_M (P \vp) k dv_g = \mu \int_M \beta \vp k dv_g, 
 \end{equation*}
and since we observed that $\mu >0$, we deduce that 
\begin{equation*} 
\int_M \beta \vp k dv_g = 0.
 \end{equation*}
 Hence, since $w = \vp - k$, we have 
\begin{equation} \label{eq:intwi}
  \int_M \beta w^2 dv_g = \int_M \beta \vp^2dv_g + \int_M \beta k^2dv_g \ge 1 
  \end{equation}
by assumption and since $\beta \geq 0$. By H\"older and Sobolev inequalities and since $\Vert \beta \Vert_{L^{\frac{n}{2}}} = 1$, we obtain
\[ \Vert w \Vert_{H^1} \geq C^{-1} \Vert w \Vert_{L^{\frac{2n}{n-2}}} = C^{-1} \Vert w \Vert_{L^{\frac{2n}{n-2}}} \Vert \beta \Vert_{L^{\frac{n}{2}}}^{\frac12} \geq C^{-1} \left( \int_M \beta w^2 dv_g\right)^{\frac12} \geq C^{-1}.  \]
Using this, together with \eqref{eq:dual2} and taking the infimum over $\beta$ yields
\[ \Lambda_{k_*}(P) \geq C^{-2} C_e^{-1} >0. \]
\end{proof}

\bibliographystyle{amsplain}
\bibliography{biblio}

\def \cfac#1{\ifmmode\setbox7\hbox{$\accent"5E#1$}\else
  \setbox7\hbox{\accent"5E#1}\penalty 10000\relax\fi\raise 1\ht7
  \hbox{\lower1.15ex\hbox to 1\wd7{\hss\accent"13\hss}}\penalty 10000
  \hskip-1\wd7\penalty 10000\box7}
\begin{bibdiv}
\begin{biblist}

\bib{AmmannHumbert}{article}{
      author={Ammann, B.},
      author={Humbert, E.},
       title={The second {Y}amabe invariant},
        date={2006},
        ISSN={0022-1236},
     journal={J. Funct. Anal.},
      volume={235},
      number={2},
       pages={377\ndash 412},
         url={https://doi.org/10.1016/j.jfa.2005.11.006},
      review={\MR{2225458}},
}

\bib{AmmannDahlHumbert}{article}{
      author={Ammann, Bernd},
      author={Dahl, Mattias},
      author={Humbert, Emmanuel},
       title={Smooth yamabe invariant and surgery},
        date={2008},
     journal={Journal of Differential Geometry},
      volume={94},
       pages={1\ndash 58},
         url={https://api.semanticscholar.org/CorpusID:10524844},
}

\bib{AubinScalaire}{article}{
      author={Aubin, Thierry},
       title={M\'etriques riemanniennes et courbure},
        date={1970},
        ISSN={0022-040X,1945-743X},
     journal={J. Differential Geometry},
      volume={4},
       pages={383\ndash 424},
         url={http://projecteuclid.org/euclid.jdg/1214429638},
      review={\MR{279731}},
}

\bib{AubinYamabe}{article}{
      author={Aubin, Thierry},
       title={\'equations diff\'erentielles non lin\'eaires et probl\`eme de
  {Y}amabe concernant la courbure scalaire},
        date={1976},
        ISSN={0021-7824,1776-3371},
     journal={J. Math. Pures Appl. (9)},
      volume={55},
      number={3},
       pages={269\ndash 296},
      review={\MR{431287}},
}

\bib{CAP2}{article}{
      author={Cheikh~Ali, Hussein},
      author={Premoselli, Bruno},
       title={Least-energy solutions for the {B}r\'ezis-{N}irenberg problem in
  the non-coercive case in dimension $3$},
        date={2025},
     journal={J. Eur. Math. Soc. (JEMS)},
        note={To appear},
}

\bib{Cwikel}{article}{
      author={Cwikel, Michael},
       title={Weak type estimates for singular values and the number of bound
  states of {S}chr\"odinger operators},
        date={1977},
        ISSN={0003-486X},
     journal={Ann. of Math. (2)},
      volume={106},
      number={1},
       pages={93\ndash 100},
         url={https://doi.org/10.2307/1971160},
      review={\MR{473576}},
}

\bib{ElSayed}{article}{
      author={El~Sayed, S.},
       title={Second eigenvalue of the {Y}amabe operator and applications},
        date={2014},
        ISSN={0944-2669},
     journal={Calc. Var. Partial Differential Equations},
      volume={50},
      number={3-4},
       pages={665\ndash 692},
         url={https://doi.org/10.1007/s00526-013-0651-3},
      review={\MR{3216829}},
}

\bib{Fekete}{article}{
      author={Fekete, M.},
       title={On the distribution of roots of algebraic equations with integral
  coefficients},
    language={German},
        date={1923},
        ISSN={0025-5874},
     journal={Math. Z.},
      volume={17},
       pages={228\ndash 249},
         url={https://eudml.org/doc/167739},
}

\bib{Frank}{article}{
      author={Frank, Rupert~L.},
       title={The lieb-thirring inequalities: Recent results and open
  problems},
        date={2020-07},
     journal={arXiv e-prints},
       pages={arXiv:2007.09326},
      eprint={2007.09326},
}

\bib{FrankLT}{incollection}{
      author={Frank, Rupert~L.},
       title={The {L}ieb-{T}hirring inequalities: recent results and open
  problems},
        date={[2021] \copyright 2021},
   booktitle={Nine mathematical challenges---an elucidation},
      series={Proc. Sympos. Pure Math.},
      volume={104},
   publisher={Amer. Math. Soc., Providence, RI},
       pages={45\ndash 86},
         url={https://doi.org/10.1090/pspum/104/01877},
      review={\MR{4337417}},
}

\bib{FrankGontierLewin}{article}{
      author={Frank, Rupert~L.},
      author={Gontier, David},
      author={Lewin, Mathieu},
       title={Optimizers for the finite-rank lieb-thirring inequality},
        date={2025},
        ISSN={0002-9947},
     journal={Amer. J. Math.},
      volume={147},
      number={2},
       pages={503\ndash 560},
}

\bib{GGM78}{article}{
      author={Glaser, V.},
      author={Grosse, H.},
      author={Martin, A.},
       title={Bounds on the number of eigenvalues of the {S}chr\"odinger
  operator},
        date={1978},
        ISSN={0010-3616,1432-0916},
     journal={Comm. Math. Phys.},
      volume={59},
      number={2},
       pages={197\ndash 212},
         url={http://projecteuclid.org/euclid.cmp/1103901610},
      review={\MR{491613}},
}

\bib{GurskyPerez}{article}{
      author={Gursky, Matthew~J.},
      author={P\'{e}rez-Ayala, Samuel},
       title={Variational properties of the second eigenvalue of the conformal
  {L}aplacian},
        date={2022},
        ISSN={0022-1236},
     journal={J. Funct. Anal.},
      volume={282},
      number={8},
       pages={Paper No. 109371, 60},
         url={https://doi.org/10.1016/j.jfa.2021.109371},
      review={\MR{4372143}},
}

\bib{Hassannezhad}{article}{
      author={Hassannezhad, Asma},
       title={Conformal upper bounds for the eigenvalues of the laplacian and
  steklov problem,},
        date={2011},
        ISSN={0012-7094},
     journal={J. Funct. Anal.},
      volume={261},
      number={12},
       pages={0022\ndash 1236},
  url={https://www.sciencedirect.com/science/article/pii/S0022123611002928},
}

\bib{HebSob}{book}{
      author={Hebey, Emmanuel},
       title={Nonlinear analysis on manifolds: {S}obolev spaces and
  inequalities},
      series={Courant Lecture Notes in Mathematics},
   publisher={New York University Courant Institute of Mathematical Sciences},
     address={New York},
        date={1999},
      volume={5},
        ISBN={0-9658703-4-0; 0-8218-2700-6},
      review={\MR{1688256 (2000e:58011)}},
}

\bib{HebeyVaugon}{article}{
      author={Hebey, Emmanuel},
      author={Vaugon, Michel},
       title={The best constant problem in the {S}obolev embedding theorem for
  complete {R}iemannian manifolds},
        date={1995},
        ISSN={0012-7094},
     journal={Duke Math. J.},
      volume={79},
      number={1},
       pages={235\ndash 279},
         url={https://doi.org/10.1215/S0012-7094-95-07906-X},
      review={\MR{1340298}},
}

\bib{HormanderVolume3}{book}{
      author={H\"ormander, Lars},
       title={The analysis of linear partial differential operators. {III}},
      series={Classics in Mathematics},
   publisher={Springer, Berlin},
        date={2007},
        ISBN={978-3-540-49937-4},
         url={https://doi.org/10.1007/978-3-540-49938-1},
        note={Pseudo-differential operators, Reprint of the 1994 edition},
      review={\MR{2304165}},
}

\bib{HumbertPetridesPremoselli}{article}{
      author={Humbert, Emmanuel},
      author={Petrides, Romain},
      author={Premoselli, Bruno},
       title={Extremising eigenvalues of the gjms operators in a fixed
  conformal class},
        date={2025},
        note={arXiv:2505.08280},
}

\bib{KarpukhinInvent}{article}{
      author={Karpukhin, Mikhail},
       title={Index of minimal spheres and isoperimetric eigenvalue
  inequalities},
        date={2021},
     journal={Inventiones Mathematicae},
      volume={223},
      number={1},
       pages={335\ndash 377},
}

\bib{KNPP}{article}{
      author={Karpukhin, Mikhail},
      author={Nadirashvili, Nikolai},
      author={Penskoi, Alexei},
      author={Polterovich, Iosif},
       title={An isoperimetric inequality for laplace eigenvalues on the
  sphere},
        date={202106},
     journal={Journal of Differential Geometry},
      volume={118},
}

\bib{KNPP2}{incollection}{
      author={Karpukhin, Mikhail},
      author={Nadirashvili, Nikolai},
      author={Penskoi, Alexei~V.},
      author={Polterovich, Iosif},
       title={Conformally maximal metrics for {L}aplace eigenvalues on
  surfaces},
        date={[2022] \copyright 2022},
   booktitle={Surveys in differential geometry 2019. {D}ifferential geometry,
  {C}alabi-{Y}au theory, and general relativity. {P}art 2},
      series={Surv. Differ. Geom.},
      volume={24},
   publisher={Int. Press, Boston, MA},
       pages={205\ndash 256},
      review={\MR{4479722}},
}

\bib{KSminmax}{article}{
      author={Karpukhin, Mikhail},
      author={Stern, Daniel},
       title={Min-max harmonic maps and a new characterization of conformal
  eigenvalues},
        date={2023},
     journal={J. Eur. Math. Soc.},
       pages={1\ndash 59},
}

\bib{Kobayashi}{article}{
      author={Kobayashi, Osamu},
       title={Scalar curvature of a metric with unit volume.},
        date={1987/88},
     journal={Mathematische Annalen},
      volume={279},
      number={1-2},
       pages={253\ndash 266},
         url={http://eudml.org/doc/164321},
}

\bib{Korevaar}{article}{
      author={Korevaar, Nicholas},
       title={Upper bounds for eigenvalues of conformal metrics},
        date={1993},
     journal={Journal of Differential Geometry},
      volume={37},
      number={1},
       pages={73\ndash 93},
}

\bib{LevinSolomyak}{article}{
      author={Levin, Daniel},
      author={Solomyak, Michael},
       title={The rozenblum-lieb-cwikel inequality for markov generators},
        date={1997},
     journal={J. Anal. Math.},
      volume={71},
       pages={173\ndash 193},
         url={https://doi.org/10.1007/BF02788029},
}

\bib{LiYau}{article}{
      author={Li, Peter},
      author={Yau, Shing~Tung},
       title={On the schr\"odinger equation and the eigenvalue problem},
    language={en},
        date={1983},
     journal={Comm. Math. Phys.},
      volume={88},
      number={2},
       pages={309\ndash 318},
         url={http://dml.mathdoc.fr/item/1103922378},
}

\bib{Lieb1}{article}{
      author={Lieb, Elliott},
       title={Bounds on the eigenvalues of the {L}aplace and {S}chroedinger
  operators},
        date={1976},
        ISSN={0002-9904},
     journal={Bull. Amer. Math. Soc.},
      volume={82},
      number={5},
       pages={751\ndash 753},
         url={https://doi.org/10.1090/S0002-9904-1976-14149-3},
      review={\MR{407909}},
}

\bib{Lieb2}{incollection}{
      author={Lieb, Elliott~H.},
       title={The number of bound states of one-body {S}chroedinger operators
  and the {W}eyl problem},
        date={1980},
   booktitle={Geometry of the {L}aplace operator ({P}roc. {S}ympos. {P}ure
  {M}ath., {U}niv. {H}awaii, {H}onolulu, {H}awaii, 1979)},
      series={Proc. Sympos. Pure Math.},
      volume={XXXVI},
   publisher={Amer. Math. Soc., Providence, RI},
       pages={241\ndash 252},
      review={\MR{573436}},
}

\bib{LiebThirring75}{article}{
      author={Lieb, Elliott~H.},
      author={Thirring, Walter~E.},
       title={Bound for the kinetic energy of fermions which proves the
  stability of matter},
        date={1975},
     journal={Phys. Rev. Lett.},
      volume={35},
      number={11},
       pages={687\ndash 689},
         url={https://ui.adsabs.harvard.edu/abs/1975PhRvL..35..687L},
}

\bib{LiebThirring91}{book}{
      author={Lieb, Elliott~H.},
      author={Thirring, Walter~E.},
       title={Inequalities for the moments of the eigenvalues of the
  schr{\"o}dinger hamiltonian and their relation to sobolev inequalities},
    language={English (US)},
   publisher={Springer Berlin Heidelberg},
        date={2005},
        ISBN={3540420835},
}

\bib{Martynyuk}{article}{
      author={Martynyuk, Pavel},
       title={Conformally critical metrics and optimal bounds for dirac
  eigenvalues on spin surfaces},
        date={2026},
      eprint={2604.14840},
         url={https://arxiv.org/abs/2604.14840},
}

\bib{NadirashviliSire1}{article}{
      author={Nadirashvili, Nikolai},
      author={Sire, Yannick},
       title={Conformal spectrum and harmonic maps},
        date={2015},
     journal={Mosc. Math.~J.},
      volume={15},
      number={1},
       pages={123\ndash 140},
         url={http://gdmltest.u-ga.fr/item/1504.07465/},
}

\bib{Petrides2}{article}{
      author={Petrides, Romain},
       title={Existence and regularity of maximal metrics for the first
  {L}aplace eigenvalue on surfaces},
        date={2014},
        ISSN={1016-443X},
     journal={Geom. Funct. Anal.},
      volume={24},
      number={4},
       pages={1336\ndash 1376},
         url={https://doi.org/10.1007/s00039-014-0292-5},
      review={\MR{3248488}},
}

\bib{Petrides3}{article}{
      author={Petrides, Romain},
       title={On the existence of metrics which maximize {L}aplace eigenvalues
  on surfaces},
        date={2018},
        ISSN={1073-7928},
     journal={Int. Math. Res. Not. IMRN},
      number={14},
       pages={4261\ndash 4355},
         url={https://doi.org/10.1093/imrn/rnx004},
      review={\MR{3830572}},
}

\bib{Petrides6}{article}{
      author={Petrides, Romain},
       title={Maximizing one laplace eigenvalue on n-dimensional manifolds},
        date={2022},
      eprint={2211.15636},
         url={https://arxiv.org/pdf/2211.15636},
}

\bib{Petrides4}{article}{
      author={Petrides, Romain},
       title={A variational method for functionals depending on eigenvalues},
        date={2024},
      eprint={2211.15632},
         url={https://arxiv.org/abs/2211.15632},
}

\bib{PremoselliVetois4}{article}{
      author={Premoselli, Bruno},
      author={V\'etois, J\'er\^ome},
       title={Nonexistence of minimisers for the second conformal eigenvalue
  near the round sphere in low dimensions},
        date={2024},
     journal={J. Differential Geom.},
        note={To appear},
}

\bib{ReedSimon75}{book}{
      author={Reed, Michael},
      author={Simon, Barry},
       title={Methods of modern mathematical physics. ii. fourier analysis,
  self-adjointness},
   publisher={New-York: Academic Press},
     address={New-York},
        date={1975},
        ISBN={0-12-585002-6},
}

\bib{ReedSimon78}{book}{
      author={Reed, Michael},
      author={Simon, Barry},
       title={Methods of modern mathematical physics. iv. analysis of
  operators},
   publisher={New-York: Academic Press},
     address={New-York},
        date={1978},
        ISBN={-12-585004-2},
}

\bib{Rozenblum1}{article}{
      author={Rozenblum, G.~V.},
       title={Distribution of the discrete spectrum of singular differential
  operators},
        date={1976},
        ISSN={0021-3446},
     journal={Izv. Vyss. Uebn. Zaved. Matematika},
      number={1(164)},
       pages={75\ndash 86},
      review={\MR{430557}},
}

\bib{SchoenYamabe}{article}{
      author={Schoen, Richard},
       title={Conformal deformation of a {R}iemannian metric to constant scalar
  curvature},
        date={1984},
        ISSN={0022-040X},
     journal={J. Differential Geom.},
      volume={20},
      number={2},
       pages={479\ndash 495},
         url={http://projecteuclid.org/euclid.jdg/1214439291},
      review={\MR{788292}},
}

\bib{Trudinger}{article}{
      author={Trudinger, Neil~S.},
       title={Remarks concerning the conformal deformation of {R}iemannian
  structures on compact manifolds},
        date={1968},
     journal={Ann. Scuola Norm. Sup. Pisa (3)},
      volume={22},
       pages={265\ndash 274},
      review={\MR{0240748}},
}

\end{biblist}
\end{bibdiv}

\end{document}